\documentclass[a4paper,11pt]{article}
\usepackage{amsmath,amssymb,amsthm}
\usepackage[margin=26mm]{geometry}
\usepackage{graphicx}

\usepackage[hidelinks]{hyperref}
\theoremstyle{definition}
\newtheorem{thm}{Theorem}[section]
\newtheorem{prop}[thm]{Proposition}
\newtheorem{lem}[thm]{Lemma}
\newtheorem{cor}[thm]{Corollary}
\newtheorem{ex}[thm]{Example}
\numberwithin{equation}{section}
\allowdisplaybreaks[2]
\title{Differential geometry of curves passing through\\ corank-one singular points}
\author{Hiroyuki Hayashi}
\date{}
\AtEndDocument{%
  \par\bigskip
  \noindent\hfill
  \begin{minipage}{0.45\textwidth}
    \small\raggedright
    HIROYUKI HAYASHI\\
    General Education Division,\\
    National Institute of Technology (KOSEN),\\
    Miyakonojo College,\\
    473-1 Yoshio-cho, Miyakonojo,\\
    Miyazaki 885-8567, Japan\\
    \texttt{hayashi@cc.miyakonojo-nct.ac.jp}
  \end{minipage}\par
}
\begin{document}
\maketitle
\setlength{\abovedisplayskip}{8pt plus 2pt minus 2pt}
\setlength{\belowdisplayskip}{8pt plus 2pt minus 2pt}
\setlength{\belowdisplayshortskip}{5pt plus 2pt minus 2pt}
\begin{abstract}
We study curves passing through corank-one singular points of surfaces in Euclidean three-space. We consider Whitney umbrellas and non-frontal surface-germs whose \(2\)-jets are \(\mathcal A\)-equivalent to \((u,v^2,0)\) or \((u,uv,0)\). We relate the Taylor coefficients of the curvature functions of the Darboux frame to self-intersection curves, contours and contact with planes. We then consider support functions with respect to two vector fields of the frame. Under finite multiplicity assumptions, we show that the orders of vanishing of a support function on a ruling determine whether the striction curve extends smoothly to the origin. Along a line of curvature, we determine the orders of contact with a contour and a plane section in the source and give the first nonzero coefficients of the differences. We also give a criterion for the line of curvature and a given self-intersection curve to have the same limiting tangent line.
\end{abstract}

\section{Introduction}

Let \(\gamma\) be a regular curve on a regular surface in Euclidean three-space. Let \(e\) be the unit tangent vector of \(\gamma\) and \(n\) a unit normal vector of the surface along \(\gamma\). Putting \(b=n\times e\), we obtain an orthonormal frame \(\{e,b,n\}\) along \(\gamma\), called the Darboux frame. The geodesic curvature, the normal curvature and the geodesic torsion are given by the Frenet--Serret type formulas for this frame. Their vanishing characterizes geodesics, asymptotic curves and lines of curvature, respectively.

If a surface has a singular point, we cannot always take a smooth unit normal vector field in a neighborhood of the singular point. For example, at the singular point of a Whitney umbrella, the limiting normal line depends on the choice of a curve passing through the singular point. However, along the image of a curve of finite multiplicity in the source of a Whitney umbrella, we can take a smooth unit normal vector field even at the singular point \cite{Hayashi}. Moreover, even if the curve itself is singular, we can take a smooth unit tangent vector field along the curve provided that its velocity has a zero of finite order. Thus we can consider the Darboux frame along a curve on a surface which is not a frontal.

In \cite{Hayashi}, the author constructed a Darboux frame along the image of each curve of finite multiplicity passing through the origin in the source of a Whitney umbrella. The author studied the orders of the curvature functions and the geometric meanings of their Taylor coefficients, and investigated singularities of developable surfaces along these curves. For the geometry of Whitney umbrellas and curves on them, see also \cite{West,BW,FH,Hashibori}. For corank-one singular points and contact with planes, see \cite{Mond,MN,SajiS,Shimada,FHheight,Hheight}, and for the geometry of fronts, see \cite{SUY}.

What geometric properties of a curve through a corank-one singular point can we determine from the Taylor coefficients of the curvature functions? In particular, we are interested in the relation between the curve and a self-intersection curve or a contour of the surface.

Let \(F:(\mathbb R^2,0)\to(\mathbb R^3,0)\) be a map-germ of corank one. In addition to a Whitney umbrella \(W\), we consider map-germs \(X\) and \(Y\) whose \(2\)-jets are \(\mathcal A\)-equivalent to
\[
 (u,v^2,0)\quad\text{and}\quad (u,uv,0),
\]
respectively. We impose the finite-order conditions given in Sections~\ref{sec:X} and~\ref{sec:Y}, which imply that \(X\) and \(Y\) are not frontals. Let \(c:(\mathbb R,0)\to(\mathbb R^2,0)\) be a curve-germ of finite multiplicity and put \(\gamma=F\circ c\). Factoring out powers of \(t\) from \(\gamma'\) and \((F_u\times F_v)\circ c\), we obtain a Darboux frame along \(\gamma\). We denote by \(\kappa_1,\kappa_2\) and \(\kappa_3\) the curvature functions corresponding to the geodesic curvature, the normal curvature and the geodesic torsion, respectively.

We give an example for \(Y\). Let \(s\) be the multiplicity of \(v\mapsto Y(0,v)\) in the coordinates of Section~\ref{sec:Y}. Under the assumptions of Theorem~\ref{ch5:3}, if \(s\) is odd, then \(Y\) is injective in a neighborhood of the origin. If \(s\) is even, then the closure of the inverse image of the set of double points is a regular curve-germ. In the latter case, for \(c(t)=(h(t),t^m)\) with \(h(t)=O(t^{sm})\), the limiting tangent line of \(\gamma\) coincides with that of the self-intersection curve if and only if the coefficient of \(t^{m-1}\) in \(\kappa_2\) vanishes. If the coefficient of \(t^{m-1}\) in \(\kappa_3\) vanishes, then \(\gamma\) and the contour in the direction of \(b(0)\) have the same limiting tangent line (Theorem~\ref{ch5:4}).

We next consider a family of planes along a curve. Let \(w\) be a unit vector field along \(\gamma\). Following Izumiya, Saji and Takeuchi \cite[Appendix~A]{IST2017}, we call
\[
 G_w(t,x)=\langle x-\gamma(t),w(t)\rangle
\]
the support function of \(\gamma\) with respect to \(w\). For a fixed \(x\), the equality \(G_w(t,x)=0\) means that \(x\) lies in the plane through \(\gamma(t)\) perpendicular to \(w(t)\). We study how the order of vanishing depends on \(x\).

Izumiya and Otani \cite{IO} studied a developable surface tangent to a regular surface along a curve on it. Hananoi and Izumiya \cite{HI} studied a developable surface normal to the surface along the curve. Izumiya, Saji and Takeuchi \cite{IST2017} considered these two developable surfaces along a cuspidal edge. In the appendix of \cite{IST2017}, they obtained conditions on the invariants of the developable surfaces by differentiating the support functions with respect to \(n\) and \(b\). In \cite{Hayashi,HayashiRuled}, the author considered ruled surfaces for which the derivative of the director curve may vanish to finite order. In particular, in \cite{HayashiRuled}, the author studied the behavior of the striction curve and its relation to the singularities of pseudo-cylindrical ruled surfaces.

In our case, both \(\gamma'\) and \(w'\) may vanish at the origin. If \(w'\) vanishes to order \(j\), the first \(j\) derivatives of \(G_w(t,x)\) with respect to \(t\) vanish at the origin for any \(x\), where \(w=n\) or \(b\). The derivative of order \(j+1\), together with \(G_w(0,x)\), determines a ruling. Suppose that the derivative of the unit director curve is of finite multiplicity at the origin. We show that the striction curve extends smoothly to the origin if and only if there is a point on this ruling at which the order of the support function is strictly greater than at all the other points. This point is the limiting point of the striction curve (Theorem~\ref{thm:orders} and Corollary~\ref{cor:striction}).

We next consider lines of curvature passing through a singular point. The configurations of lines of curvature near a Whitney umbrella were studied by Garcia, Guti\'errez and Sotomayor \cite{GGS} and Tari \cite{Tari}. In particular, Tari \cite[Section~2.2]{Tari} determined the coefficients of the two lines of curvature tangent to the null direction in the source. We give a proof of this result using the Darboux frame and apply the same method to \(X\) and \(Y\). We then compare a line of curvature with a contour and a plane section by means of the two support functions.

Let \(\gamma\) be a line of curvature. Since \(\kappa_3\equiv0\), we have
\[
 e'=\kappa_1 b+\kappa_2 n,\qquad
 b'=-\kappa_1 e,\qquad n'=-\kappa_2 e.
\]
Thus we can take \(b\) and \(n\) as the director curves of the osculating and normal developables, respectively. In particular, if the osculating developable is a cylinder, then \(b\) is constant. Since \(\langle e,b(0)\rangle=0\) and \(\gamma(0)=0\), the curve \(\gamma\) lies in the plane \(b(0)^\perp\). Moreover, since \(\langle n,b(0)\rangle=0\), it lies on the contour in the direction of \(b(0)\). Under the assumptions of Corollary~\ref{cor:ch6-cylinder-coincidence}, each of these two conditions also implies that the osculating developable is a cylinder.

If the osculating developable is not a cylinder, how is the order of contact of the line of curvature with the contour related to the order of vanishing of \(b'\)?

To state our result, we recall the notion of a \(k\)-th pseudo-cylindrical ruled surface \cite{HayashiRuled}. Let \(\xi\) be the unit director curve of a ruled surface. If
\[
 \xi'(t)=t^k\widetilde{\xi}(t),\qquad \widetilde{\xi}(0)\ne0,
\]
then the ruled surface is called \(k\)-th pseudo-cylindrical. We include the non-cylindrical case \(k=0\). Along a line of curvature, the invariant \(\delta_o\) of the osculating developable is given by \(\delta_o=\kappa_1\). Hence \(k=\operatorname{ord}_0\delta_o\) if this order is finite.

Let \(c_P,c_C\) and \(c_S\) be the curves in the source corresponding to the line of curvature, the contour in the direction of \(b(0)\) and the section by the plane \(b(0)^\perp\), respectively. We choose these curves as in Section~\ref{sec:osc-dev} and write
\[
 c_i(t)=(u_i(t),t^m)\qquad (i=P,C,S).
\]
Fixing the coordinates of the normal form and the parameter \(t\), we put
\[
 L_C=\operatorname{ord}_0(u_P-u_C),\qquad
 L_S=\operatorname{ord}_0(u_P-u_S).
\]
For example, if \(L_C\) is finite, \(c_P\) and \(c_C\) have the same \((L_C-1)\)-jet and different \(L_C\)-jets at the origin.

Put \(g_{w,x}(t)=G_w(t,x)\). We show that \(g_{b,0}\) and the height function \(\langle\gamma,b(0)\rangle\) have the same order, whereas \(g_{n,b(0)}-g_{n,0}\) measures the vanishing of the contour equation along \(\gamma\). Under the assumptions of Theorem~\ref{thm:exact-contact}, we have \(L_S=\operatorname{ord}_0 g_{b,0}\) and
\[
\begin{array}{c|cc}
 F & L_C & L_S\\ \hline
 W & k+2m+1 & k+2m+1\\
 X\ (a_{03}=0) & k+2m+1 & k+2m+1\\
 X\ (a_{03}\ne0) & k+m+1 & k+2m+1\\
 Y & k+sm+1 & k+sm+1
\end{array}
\]
where \(a_{03}\) is the third partial derivative with respect to \(v\) of the third component of \(X\) at the origin.

For a Whitney umbrella with \(m=1\), we have \(L_C=L_S=k+3\). If \(b'(0)\ne0\), then \(c_P\) and \(c_C\) have the same \(2\)-jet and different \(3\)-jets. If \(b'\) has a simple zero at the origin, then they have the same \(3\)-jet and different \(4\)-jets. Thus we can also determine \(k\) from the order of contact of the two curves in the source. We have \(L_C=L_S\) except for \(X\) with \(a_{03}\ne0\), in which case \(L_S-L_C=m\).

We also give the first nonzero coefficients of \(u_P-u_C\) and \(u_P-u_S\) (Theorem~\ref{thm:coeff}). In particular, the former involves the first nonzero coefficients of both \(\kappa_1\) and \(\kappa_2\).

Finally, we consider the normal developable along a line of curvature. As mentioned above, a coefficient of \(\kappa_2\) gives information on the limiting tangent line of the self-intersection curve. Since the invariant \(\delta_n\) of the normal developable along a line of curvature is given by \(\delta_n=\kappa_2\), we compare the line of curvature with the self-intersection curve.

Let \(c_D(t)=(u_D(t),t^m)\) be a curve in the source such that \(F\circ c_D\) parametrizes a self-intersection curve of \(F\). Under the assumptions of Theorem~\ref{thm:normal-double}, the coefficient of \(t^{m-1}\) in \(\delta_n\) is a nonzero multiple of the coefficient of \(t^{2m}\) in \(u_P-u_D\) for \(W\), and of the coefficient of \(t^{sm}\) in \(u_P-u_D\) for \(Y\) with \(s\) even. In both cases the limiting tangent lines of the two image curves are distinct.

For \(X\) with \(a_{03}=0\), the coefficient of \(t^{2m}\) in \(u_P-u_D\) appears in the coefficient of \(t^{3m-2}\) in \(\sigma_n\), where \(\sigma_n\) is an invariant of the normal developable related to its striction curve. In particular, under the non-vanishing conditions in Theorem~\ref{thm:normal-double}, the two image curves have the same limiting tangent line if and only if
\[
 \operatorname{ord}_0\sigma_n\ge 4m-2.
\]
Equivalently, \(\operatorname{ord}_0g_{b,s_n(0)}\ge k+4m+1\), where \(s_n\) is the striction curve of the normal developable (Theorem~\ref{thm:common-tangent}).

This paper is organized as follows. In Section~\ref{sec:pre}, we give some preliminaries. In Sections~\ref{sec:X} and~\ref{sec:Y}, we construct the Darboux frame along curves on \(X\) and \(Y\), respectively, and study the geometric meanings of the coefficients of the curvature functions. In Section~\ref{sec:lines}, we consider lines of curvature through the singular points of \(W,X\) and \(Y\). In Section~\ref{ch:developables}, we study the orders of support functions and their relation to striction curves. In Section~\ref{sec:principal-developables}, we apply these results to lines of curvature and compare them with contours, plane sections and self-intersection curves.

\section{Preliminaries}\label{sec:pre}

All maps are smooth. Let \(F:(\mathbb R^2,0)\to(\mathbb R^3,0)\) be a map-germ with \(\operatorname{rank}dF_0=1\). The type of \(F\) refers to the \(\mathcal A\)-equivalence class of its \(2\)-jet. We use the Euclidean metric in the given target coordinates. A \emph{frontal} admits a smooth unit normal field \(\nu\) perpendicular to the image of \(dF\). It is a \emph{front} if the lift \((F,\nu)\) is an immersion for such a field \cite{Ishikawa,SUY}.

For a scalar or vector function \(f(t)\), let \(\operatorname{ord}_0 f\) be the least \(j\ge0\) with \(f^{(j)}(0)\ne0\), or \(\infty\) if \(f\) is flat. A curve \(c\) through the origin has \emph{finite multiplicity} if \(\operatorname{ord}_0 c<\infty\) (see \cite{Fukui2017}). We denote Taylor coefficients by \(h_j=h^{(j)}(0)/j!\) and \(\kappa_{i,j}=\kappa_i^{(j)}(0)/j!\). For a surface \(F=(u,p,q)\), we use derivatives \(a_{ij}=\partial_u^i\partial_v^j q(0,0)\) and \(b_j=B^{(j)}(0)\), where \(B\) is specified in each parametrization.

\medskip\noindent\textbf{The Darboux frame.}
Let \(\gamma=F\circ c\). Following \cite{Hayashi}, suppose that
\[
 \gamma'=t^r\mathcal E,\qquad (F_u\times F_v)\circ c=t^\ell\mathcal N,
 \qquad \mathcal E(0),\mathcal N(0)\ne0.
\]
The Darboux frame and the limiting tangent line are given by
\[
 \boldsymbol e=\frac{\mathcal E}{\|\mathcal E\|},\qquad
 \boldsymbol n=\frac{\mathcal N}{\|\mathcal N\|},\qquad
 \boldsymbol b=\boldsymbol n\times\boldsymbol e,\qquad
 L_\gamma=\mathbb R\boldsymbol e(0).
\]
The Frenet--Serret type formulas are
\[
\begin{pmatrix}
\boldsymbol e'\\ \boldsymbol b'\\ \boldsymbol n'
\end{pmatrix}
=\begin{pmatrix}
0&\kappa_1&\kappa_2\\
-\kappa_1&0&\kappa_3\\
-\kappa_2&-\kappa_3&0
\end{pmatrix}
\begin{pmatrix}
\boldsymbol e\\ \boldsymbol b\\ \boldsymbol n
\end{pmatrix}.
\]
Here a prime denotes differentiation with respect to \(t\). We call the smooth functions \(\kappa_1,\kappa_2,\kappa_3\) determined by these formulas the \emph{curvature functions}.
For \(t>0\), the geodesic curvature, normal curvature and geodesic torsion are
\[
 (\kappa_g,\kappa_\nu,\tau_g)=\frac{1}{\|\gamma'\|}(\kappa_1,\kappa_2,\kappa_3).
\]
On the regular part, the equations for geodesics and lines of curvature are \(\kappa_1=0\) and \(\kappa_3=0\), respectively.
Using \(\mathcal E\) and \(\mathcal N\), we have
\[
\kappa_1=
\frac{\langle\mathcal E',\mathcal N\times\mathcal E\rangle}
{\|\mathcal E\|^2\|\mathcal N\|},
\qquad
\kappa_2=
\frac{\langle\mathcal E',\mathcal N\rangle}
{\|\mathcal E\|\|\mathcal N\|},
\qquad
\kappa_3=-\frac{\langle\mathcal N',\mathcal N\times\mathcal E\rangle}
{\|\mathcal E\|\|\mathcal N\|^2}.
\]

\medskip\noindent\textbf{Contours.}
The contour in a fixed unit direction \(\boldsymbol a\) is the set of points on the regular part where \(\langle F_u\times F_v,\boldsymbol a\rangle=0\). Following \cite{Hayashi}, we call \(\gamma\) a \emph{\(j\)-th order approximate contour} in this direction if
\(\langle\boldsymbol n(t),\boldsymbol a\rangle=O(t^{j+1})\).
This condition concerns the given parametrization. It does not imply that \(c\) and a curve parametrizing the contour in the source have the same \(j\)-jet.

If \(d\ge1\) and \(\kappa_2,\kappa_3=O(t^{d-1})\), then
\begin{equation}\label{eq:common-contour-order}
\langle\boldsymbol n(t),\boldsymbol b(0)\rangle
=-\frac{\kappa_{3,d-1}}{d}t^d+O(t^{d+1}).
\end{equation}
Indeed, the derivative of the left-hand side is
\(-\kappa_2\langle\boldsymbol e(t),\boldsymbol b(0)\rangle
-\kappa_3\langle\boldsymbol b(t),\boldsymbol b(0)\rangle\).
The two inner products are \(O(t)\) and \(1+O(t)\), respectively. Since the left-hand side vanishes at the origin, integration gives the formula. The condition for a \(d\)-th order approximate contour is therefore \(\kappa_{3,d-1}=0\).

\medskip\noindent\textbf{Double points.}
For \(F=(u,p,q)\) we use the smooth divided difference
\[
 [g](u,v,w)=\int_0^1g_v(u,w+x(v-w))\,dx.
\]
Since \(g(u,v)-g(u,w)=(v-w)[g](u,v,w)\), two distinct points \((u,v)\) and \((u,w)\) have the same image if and only if \([p]=[q]=0\). We take the closure of the set of double points when considering limiting tangent lines.

\section{Curves through singular points of \texorpdfstring{\((u,v^2,0)\)}{(u,v squared,0)} type}\label{sec:X}

\subsection{Frontality and the Darboux frame}
We consider \(X(u,v)=(u,p(u,v),q(u,v))\) of \((u,v^2,0)\) type, where
\[
p(u,v)=\frac{v^2}{2}+B(u)+C(u,v),\qquad
q(u,v)=\frac{a_{20}}2u^2+A(u,v).
\]
Here \(B\) has order at least two, \(A\) has order at least three, and \(C\) has order at least \(J\), where \(J\ge6\).

\begin{prop}\label{ch4:1}
Let \(v=\varphi(u)\) be the solution of \(p_v=0\). Then
\[
X\text{ is frontal}
\quad\Longleftrightarrow\quad
A_v(u,\varphi(u))\equiv0.
\]
In particular, if for some \(2\le r<J\) we have
\[
a_{21}=\cdots=a_{r-1,1}=0,\qquad a_{r1}\ne0,
\]
then \(X\) is not frontal.
\end{prop}

\begin{proof}
Since \(p_{vv}(0)=1\), the implicit function theorem gives a unique function \(\varphi\).

Suppose that \(A_v(u,\varphi(u))\equiv0\). Then both \(p_v\) and \(q_v\) are divisible by \(v-\varphi(u)\). The third component of \(\frac{X_u\times X_v}{v-\varphi(u)}\) equals one at the origin. Normalizing this vector field gives a smooth unit normal field.

Conversely, suppose that a smooth unit normal field \(\nu\) exists. Since \(X_u(0)=(1,0,0)\), we have \(\nu_1(0)=0\). Differentiating \(\langle X_v,\nu\rangle=0\) with respect to \(v\) and using \(X_v(0)=0\) and \(X_{vv}(0)=(0,1,0)\) gives \(\nu_2(0)=0\). Hence \(\nu_3\ne0\) near the origin. On \(p_v=0\), we have \(q_v\nu_3=0\), so \(A_v(u,\varphi(u))\equiv0\).

Finally, under the stated assumptions on the coefficients,
\[
A_v(u,\varphi(u))=\frac{a_{r1}}{r!}u^r+O(u^{r+1}),
\]
and hence \(X\) is not frontal.
\end{proof}

For the remainder of this section, assume that \(A_v(u,\varphi(u))\) has finite order of vanishing.

\begin{prop}\label{ch4:2}
Let \(c\) be a curve of finite multiplicity through the origin, and set \(\gamma=X\circ c\). Then both \(\gamma'\) and \((X_u\times X_v)\circ c\) have finite order of vanishing. In particular, a smooth Darboux frame along \(\gamma\) extends across the singular point.
\end{prop}

\begin{proof}
Write \(c(t)=(u(t),v(t))\). If \(u(t)\) has finite order of vanishing, so does the first component of \(\gamma\). If \(u(t)\) is flat, then \(v(t)\) has finite order of vanishing, and the leading term of the second component of \(\gamma\) is that of \(v(t)^2/2\). In either case, \(\gamma'\) has finite order of vanishing.

Now suppose that both \(p_v\circ c\) and \(q_v\circ c\) are flat. Then \(v(t)-\varphi(u(t))\) is flat, and hence so is \(A_v(u(t),\varphi(u(t)))\). By our assumption on \(A_v(u,\varphi(u))\), it follows that \(u(t)\) is flat, and thus \(v(t)\) is flat as well. This contradicts the finite multiplicity of \(c\). Consequently, \((X_u\times X_v)\circ c\) has finite order of vanishing. The Darboux frame is obtained as in Section~\ref{sec:pre}.
\end{proof}

\subsection{Curvature functions and contact with planes}
In what follows, let
\[
c(t)=(h(t),t^m),\qquad m\ge1,
\quad
h(t)=h_{2m}t^{2m}+h_{2m+1}t^{2m+1}+\cdots
\]
and set \(\gamma=X\circ c\). Then
\[
\boldsymbol e(0)=\frac{(2h_{2m},1,0)}{\sqrt{1+4h_{2m}^2}},\quad
\boldsymbol n(0)=(0,0,1),
\quad
\boldsymbol b(0)=\frac{(-1,2h_{2m},0)}{\sqrt{1+4h_{2m}^2}}.
\]
For \(t>0\), we also have
\[
\|\gamma'(t)\|=m\sqrt{1+4h_{2m}^2}\,t^{2m-1}(1+O(t)).
\]

\subsubsection{Coefficients of \texorpdfstring{\(\kappa_2\) and \(\kappa_3\)}{kappa 2 and kappa 3}}

Suppose first that \(a_{03}\ne0\). Then
\[
\begin{aligned}
\kappa_2(t)
&=\frac{ma_{03}}{2\sqrt{1+4h_{2m}^2}}t^{m-1}+O(t^m),\\
\kappa_3(t)
&=\frac{ma_{03}h_{2m}}{\sqrt{1+4h_{2m}^2}}t^{m-1}+O(t^m).
\end{aligned}
\]
Hence \(\kappa_\nu(t)\sim C t^{-m}\) as \(t\to0^+\), where \(C\ne0\). If \(h_{2m}\ne0\), then \(\tau_g(t)\sim C' t^{-m}\) as \(t\to0^+\) for some \(C'\ne0\).

Next, suppose that \(a_{03}=0\). Then \(\kappa_2,\kappa_3=O(t^{2m-1})\), with
\begin{equation}\label{eq:ch4-1}
\begin{aligned}
\kappa_{2,2m-1}
&=\frac{m}{\sqrt{1+4h_{2m}^2}}
\left(4a_{20}h_{2m}^2+4a_{12}h_{2m}+\frac{a_{04}}3\right),\\
\kappa_{3,2m-1}
&=\frac{m}{\sqrt{1+4h_{2m}^2}}
\left\{a_{12}(4h_{2m}^2-1)
+2h_{2m}\left(\frac{a_{04}}3-a_{20}\right)\right\}.
\end{aligned}
\end{equation}
Thus the normal curvature and geodesic torsion have finite limits as \(t\to0+\), given by
\[
\lim_{t\to0+}\kappa_\nu(t)
=\frac{4a_{20}h_{2m}^2+4a_{12}h_{2m}+a_{04}/3}{1+4h_{2m}^2},
\]
\[
\lim_{t\to0+}\tau_g(t)
=\frac{a_{12}(4h_{2m}^2-1)+2h_{2m}(a_{04}/3-a_{20})}{1+4h_{2m}^2}.
\]
Both limits vanish if and only if
\begin{equation}\label{eq:ch4-2}
2a_{20}h_{2m}+a_{12}=0,\qquad
6a_{12}h_{2m}+a_{04}=0.
\end{equation}

\subsubsection{The coefficient of \texorpdfstring{\(t^{3m-1}\) in \(\kappa_2\)}{t to the power 3m-1 in kappa 2}}

Suppose that \(a_{03}=0\). Assign weights \(2m\) and \(m\) to \(u\) and \(v\), respectively. The terms of weight \(5m\) in \(q\) are
\[
\frac{a_{21}}2u^2v+\frac{a_{13}}6uv^3+\frac{a_{05}}{120}v^5.
\]
Their contribution to \(\kappa_{2,3m-1}\) is
\[
\frac{m\left(60a_{21}h_{2m}^2+20a_{13}h_{2m}+a_{05}\right)}
{8\sqrt{1+4h_{2m}^2}}.
\]

In particular, if \(h_{2m+1}=\cdots=h_{3m-1}=0\), then
\begin{equation}\label{eq:ch4-3}
\begin{aligned}
\kappa_{2,3m-1}
={}&\frac{m h_{3m}
\left(24a_{20}h_{2m}^3+12a_{20}h_{2m}+6a_{12}-2a_{04}h_{2m}\right)}
{(1+4h_{2m}^2)^{3/2}}\\
&+\frac{m\left(60a_{21}h_{2m}^2+20a_{13}h_{2m}+a_{05}\right)}
{8\sqrt{1+4h_{2m}^2}}.
\end{aligned}
\end{equation}
If, in addition, either \(h_{3m}=0\) or \eqref{eq:ch4-2} holds, this reduces to
\begin{equation}\label{eq:ch4-4}
\kappa_{2,3m-1}
=\frac{m\left(60a_{21}h_{2m}^2+20a_{13}h_{2m}+a_{05}\right)}
{8\sqrt{1+4h_{2m}^2}}.
\end{equation}

\subsubsection{Coefficients of \texorpdfstring{\(\kappa_1\)}{kappa 1}}

Suppose that, for some \(1\le j<2m\),
\[
h_{2m+1}=\cdots=h_{2m+j-1}=0,\qquad h_{2m+j}\ne0.
\]
Then
\begin{equation}\label{eq:ch4-5}
\kappa_1(t)
=-\frac{j(2m+j)}{m(1+4h_{2m}^2)}h_{2m+j}t^{j-1}+O(t^j).
\end{equation}

If \(a_{03}=0\) and \(h_{2m+1}=\cdots=h_{4m-1}=0\), then
\begin{equation}\label{eq:ch4-6}
\kappa_{1,2m-1}
=\frac{m}{1+4h_{2m}^2}\left(-8h_{4m}+8b_2h_{2m}^3\right).
\end{equation}

\subsubsection{Contact with planes}
Throughout the rest of this section, assume that \(a_{03}=0\).

\begin{prop}\label{ch4:3}
The following conditions are equivalent.
\begin{enumerate}
\item \(\kappa_{2,2m-1}=0\).
\item \(\displaystyle\lim_{t\to0+}\kappa_\nu(t)=0\).
\item \(\langle\gamma(t),\boldsymbol n(0)\rangle=o(\|\gamma(t)\|^2)\).
\end{enumerate}
\end{prop}

\begin{proof}
Since \(\boldsymbol n(0)=(0,0,1)\), we have
\[
\begin{aligned}
\langle\gamma(t),\boldsymbol n(0)\rangle
={}&\frac18\left(4a_{20}h_{2m}^2+4a_{12}h_{2m}+\frac{a_{04}}3\right)t^{4m}\\
&+O(t^{4m+1}).
\end{aligned}
\]
Moreover,
\[
\|\gamma(t)\|^2=\frac{1+4h_{2m}^2}{4}t^{4m}+O(t^{4m+1}).
\]
The assertion follows from \eqref{eq:ch4-1}.
\end{proof}

Next, consider contact with the plane \(\boldsymbol b(0)^\perp\). We have
\[
\langle\gamma(t),\boldsymbol b(0)\rangle
=\frac{-h(t)+2h_{2m}p(c(t))}{\sqrt{1+4h_{2m}^2}}.
\]
Under the assumptions of \eqref{eq:ch4-5}, this gives
\[
\langle\gamma(t),\boldsymbol b(0)\rangle
=-\frac{h_{2m+j}}{\sqrt{1+4h_{2m}^2}}t^{2m+j}+O(t^{2m+j+1}).
\]
Under the assumptions of \eqref{eq:ch4-6}, we instead obtain
\[
\langle\gamma(t),\boldsymbol b(0)\rangle
=\frac{\sqrt{1+4h_{2m}^2}}{8m}\kappa_{1,2m-1}t^{4m}+O(t^{4m+1}).
\]

\subsection{Self-intersection curves and contours}
\subsubsection{Tangent directions of the self-intersection curve}
\begin{prop}\label{ch4:4}
Let \(m\ge1\) and write
\[
c(t)=(t^{2m}z(t),t^m),\qquad z(0)=h_{2m}.
\]
If \(\gamma=X\circ c\) lies on the self-intersection curve, then
\begin{equation}\label{eq:ch4-7}
60a_{21}h_{2m}^2+20a_{13}h_{2m}+a_{05}=0.
\end{equation}

Conversely, if \(h_{2m}\) is a simple root of \eqref{eq:ch4-7}, there is a unique smooth function-germ \(z(t)\) with \(z(0)=h_{2m}\) for which \(\gamma\) lies on the self-intersection curve. Its limiting tangent line is \(\mathbb R(2h_{2m},1,0)\).
\end{prop}

\begin{proof}
We use the divided differences of Section~\ref{sec:pre}. By the implicit function theorem, the equation \([p]=0\) has a unique solution of the form
\[
w=\omega(u,v)=-v+O\bigl(\|(u,v)\|^{J-1}\bigr).
\]
Substituting this into \([q]=0\) and setting \(u=t^{2m}z\) and \(v=t^m\), we obtain
\[
t^{4m}\left(\frac{a_{21}}2z^2+\frac{a_{13}}6z
+\frac{a_{05}}{120}+O(t^m)\right)=0.
\]
Dividing by \(t^{4m}\) and setting \(t=0\) gives \eqref{eq:ch4-7}.

At a simple root, the implicit function theorem determines \(z(t)\) uniquely. For all sufficiently small \(t\ne0\), we have \(\omega(t^{2m}z(t),t^m)\ne t^m\), so the resulting curve lies on the self-intersection curve. Its limiting tangent line follows from the expansion
\[
\gamma(t)=\frac{t^{2m}}2(2h_{2m},1,0)+O(t^{2m+1}).
\]
\end{proof}

Under the assumptions of \eqref{eq:ch4-4}, equation \eqref{eq:ch4-7} is equivalent to \(\kappa_{2,3m-1}=0\). The tangent directions of the self-intersection curve and the directions in which the normal curvature tends to zero generally differ.

For example, consider the surface
\[
X(u,v)=\left(u,\frac{v^2}{2},\frac{u^2-v^4}{2}+u^2v\right).
\]
Since \(q(u,v)-q(u,-v)=2u^2v\), the preimage of the self-intersection curve is given by \(u=0\). The normal curvature tends to zero in the directions \(h_{2m}=\pm1\).

\begin{figure}[!htbp]
\centering
\includegraphics[width=1\linewidth]{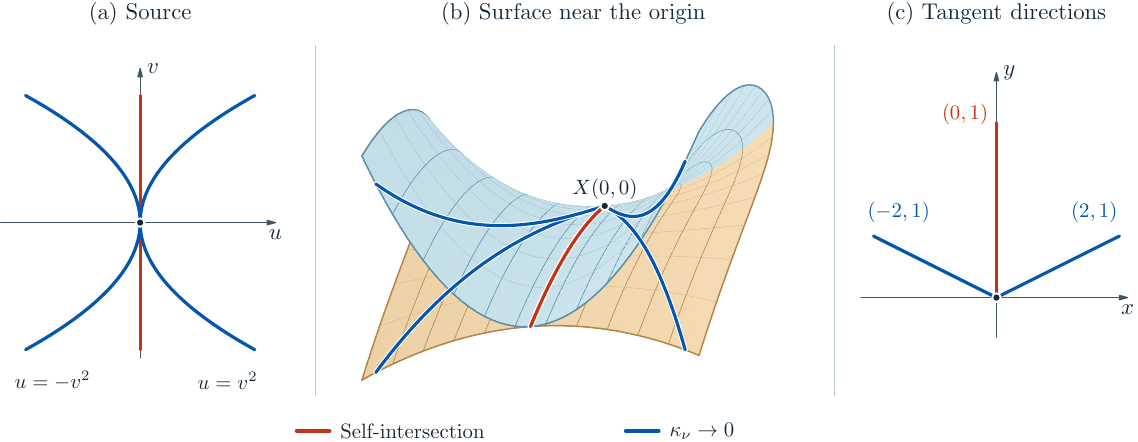}
\caption{\small The self-intersection curve (red) and the two curves along which the normal curvature tends to zero (blue). In (b), the images of \(v>0\) (light blue) and \(v<0\) (ochre) are tangent to each other along the red curve except at the origin. The curves are drawn over both images. Panel (c) gives the limiting directions in the \(xy\)-plane.}
\label{fig:directions}
\end{figure}

The root \(h_{2m}=0\) in this example is double, so existence follows from the factorization above. Figure~\ref{fig:directions} shows the three limiting tangent lines in the image of curves with the same tangent line in the source. Indeed, setting \(u=av^2\) gives \(X(av^2,v)=v^2(a,1/2,0)+O(v^4)\) for \(a=0,\pm1\).

\subsubsection{Approximate contours and tangent directions of contours}
\begin{thm}\label{ch4:5}
The curve \(\gamma\) is a \(2m\)-th order approximate contour in the direction of \(\boldsymbol b(0)\) if and only if \(\kappa_{3,2m-1}=0\). Equivalently, this holds if and only if
\begin{equation}\label{eq:ch4-8}
a_{12}(4h_{2m}^2-1)+2h_{2m}\left(\frac{a_{04}}3-a_{20}\right)=0.
\end{equation}

Suppose further that \(a_{20}-2h_{2m}a_{12}\ne0\). Then there is a unique curve on the contour in the direction of \(\boldsymbol b(0)\) parametrized in the source by \((t^{2m}z(t),t^m)\). Its limiting tangent line coincides with that of \(\gamma\) if and only if \eqref{eq:ch4-8} holds.
\end{thm}

\begin{proof}
Applying \eqref{eq:common-contour-order} with \(d=2m\) and using \eqref{eq:ch4-1} gives the approximate contour condition.

The contour equation in the direction of \(\boldsymbol b(0)\) is
\[
q_up_v-(p_u+2h_{2m})q_v=0.
\]
Substituting \(u=t^{2m}z\) and \(v=t^m\) and dividing by \(t^{3m}\) gives
\[
(a_{20}-2h_{2m}a_{12})z+\frac{a_{12}}2
-\frac{h_{2m}a_{04}}3+O(t^m)=0.
\]
By assumption, the implicit function theorem determines \(z(t)\) uniquely.

The limiting tangent lines coincide if and only if \(z(0)=h_{2m}\). Substituting this value into the preceding equation at \(t=0\) gives \eqref{eq:ch4-8}.
\end{proof}

\section{Curves through singular points of \texorpdfstring{\((u,uv,0)\)}{(u,uv,0)} type}\label{sec:Y}

\subsection{Frontality and the Darboux frame}
We consider \(Y(u,v)=(u,p(u,v),q(u,v))\) of \((u,uv,0)\) type, where
\[
p(u,v)=uv+B(v)+C(u,v),\qquad
q(u,v)=\frac{a_{20}}2u^2+A(u,v).
\]
Here \(A\) and \(B\) have order at least three, and \(C\) has order at least \(J\). We specify the required lower bound on \(J\) after Lemma~\ref{ch5:s}.

\begin{prop}\label{ch5:1}
Let \(u=\varphi(v)\) be the solution of \(p_v=0\). Then
\[
Y\text{ is frontal}
\quad\Longleftrightarrow\quad
A_v(\varphi(v),v)\equiv0.
\]
In particular, if \(A_v(-B'(v),v)\) has a nonzero coefficient of degree less than \(J\), then \(Y\) is not frontal.
\end{prop}

\begin{proof}
Since \(p_{uv}(0)=1\), the implicit function theorem gives a unique function \(\varphi\).

If \(A_v(\varphi(v),v)\equiv0\), then both \(p_v\) and \(q_v\) are divisible by \(u-\varphi(v)\). Dividing \(Y_u\times Y_v\) by this factor gives a vector field whose third component equals one at the origin. Normalization gives a smooth unit normal field.

Conversely, suppose that a smooth unit normal field \(\nu\) exists. Since \(Y_u(0)=(1,0,0)\), we have \(\nu_1(0)=0\). Differentiating \(\langle Y_v,\nu\rangle=0\) with respect to \(u\) and using \(Y_v(0)=0\) and \(Y_{uv}(0)=(0,1,0)\) gives \(\nu_2(0)=0\). Hence \(\nu_3\ne0\) near the origin. On \(p_v=0\), we have \(q_v\nu_3=0\), so \(A_v(\varphi(v),v)\equiv0\). The final assertion follows from
\[
A_v(\varphi(v),v)=A_v(-B'(v),v)+O(v^J).
\]
\end{proof}

For example, the expansion
\[
A_v(-B'(v),v)
=\frac{a_{0,3}}2v^2
+\frac{a_{0,4}-3a_{1,2}b_3}{6}v^3+O(v^4)
\]
shows that \(Y\) is not frontal if \(a_{0,3}\ne0\) or if \(a_{0,3}=0,\; a_{0,4}-3a_{1,2}b_3\ne0\).

For the remainder of this section, assume that \(A_v(-B'(v),v)\) has finite order of vanishing less than \(J\).

\begin{lem}\label{ch5:s}
Let \(n=\operatorname{ord}_0 A_v(-B'(v),v)\). Then the integer
\[
s=\min\{j\ge3:(b_j,a_{0,j})\ne(0,0)\}
\]
exists and satisfies \(s\le n+1\).
\end{lem}

\begin{proof}
Suppose that \(b_j=a_{0,j}=0\) for every \(3\le j\le n+1\). Then
\[
B'(v)=O(v^{n+1}),\qquad A_v(0,v)=O(v^{n+1}),
\]
so \(A_v(-B'(v),v)=O(v^{n+1})\), contrary to the definition of \(n\).
\end{proof}
In the rest of this section and in Sections~\ref{sec:lines}--\ref{sec:principal-developables}, we assume \(J\ge s+3\). Thus \(C(0,v)=O(v^{s+3})\).
\begin{prop}\label{ch5:2}
Let \(c\) be a curve of finite multiplicity through the origin, and set \(\gamma=Y\circ c\). Then both \(\gamma'\) and \((Y_u\times Y_v)\circ c\) have finite order of vanishing. In particular, a smooth Darboux frame along \(\gamma\) extends across the singular point.
\end{prop}

\begin{proof}
Write \(c(t)=(u(t),v(t))\). If \(u(t)\) has finite order of vanishing, so does the first component of \(\gamma\). If \(u(t)\) is flat, then \(v(t)\) has finite order of vanishing, and the leading term of the last two components is that of
\[
\frac{1}{s!}(b_s,a_{0,s})v(t)^s.
\]
Hence \(\gamma'\) has finite order of vanishing.

Now suppose that both \(p_v\circ c\) and \(q_v\circ c\) are flat. Then \(u(t)-\varphi(v(t))\) is flat, and hence so is \(A_v(\varphi(v(t)),v(t))\). By assumption, this implies that \(v(t)\) is flat, and thus \(u(t)\) is flat as well. This contradicts the finite multiplicity of \(c\). Consequently, the cross product has finite order of vanishing. The Darboux frame is obtained as in Section~\ref{sec:pre}.
\end{proof}

\subsection{Curvature functions}
In what follows, let \(c(t)=(h(t),t^m),\; m\ge1\). The limiting tangent line of \(\gamma=Y\circ c\) differs from \(\operatorname{Im}dY_0\) if and only if \(\operatorname{ord}_0h\ge sm\). We therefore assume that
\begin{equation}\label{eq:ch5-1}
h(t)=h_{sm}t^{sm}+h_{sm+1}t^{sm+1}+\cdots.
\end{equation}
Then
\[
\boldsymbol e(0)
=\frac{(s!h_{sm},b_s,a_{0,s})}
{\sqrt{(s!h_{sm})^2+b_s^2+a_{0,s}^2}},
\quad
\boldsymbol n(0)=\frac{(0,-a_{0,s},b_s)}{\sqrt{b_s^2+a_{0,s}^2}}.
\]
For \(t>0\), we also have
\[
\|\gamma'(t)\|
=\frac{m}{(s-1)!}\sqrt{(s!h_{sm})^2+b_s^2+a_{0,s}^2}\,
t^{sm-1}(1+O(t)).
\]

\subsubsection{Coefficients of \texorpdfstring{\(\kappa_2\) and \(\kappa_3\)}{kappa 2 and kappa 3}}

Both \(\kappa_2\) and \(\kappa_3\) are \(O(t^{m-1})\), with
\begin{equation}\label{eq:ch5-2}
\kappa_{2,m-1}
=\frac{m\left\{b_sa_{0,s+1}-a_{0,s}b_{s+1}-(s+1)a_{0,s}s!h_{sm}\right\}}
{s\sqrt{(s!h_{sm})^2+b_s^2+a_{0,s}^2}\sqrt{b_s^2+a_{0,s}^2}}
\end{equation}
and
\begin{equation}\label{eq:ch5-3}
\kappa_{3,m-1}
=\frac{m\left\{\begin{aligned}
&s a_{0,s}(b_s^2+a_{0,s}^2)\\
&+(s!h_{sm})(b_sa_{0,s+1}-a_{0,s}b_{s+1})\\
&-a_{0,s}(s!h_{sm})^2
\end{aligned}\right\}}
{s\sqrt{(s!h_{sm})^2+b_s^2+a_{0,s}^2}\,(b_s^2+a_{0,s}^2)}.
\end{equation}

If \(a_{0,s}\ne0\), these coefficients do not vanish simultaneously. Indeed, if \(\kappa_{2,m-1}=0\), the expression in braces in \eqref{eq:ch5-3} reduces to
\[
s a_{0,s}\left((s!h_{sm})^2+b_s^2+a_{0,s}^2\right),
\]
which is nonzero. Hence at least one of the functions \(\kappa_\nu(t)\) and \(\tau_g(t)\) is asymptotic to \(C t^{-(s-1)m}\) as \(t\to0^+\), for some \(C\ne0\).

\subsubsection{Coefficients of \texorpdfstring{\(\kappa_1\)}{kappa 1}}

Suppose that, for some \(1\le j<m\),
\[
h_{sm+1}=\cdots=h_{sm+j-1}=0,\qquad h_{sm+j}\ne0.
\]
Then
\[
\kappa_{1,j-1}
=-\frac{(s-1)!\,j(sm+j)\sqrt{b_s^2+a_{0,s}^2}}
{m\left\{(s!h_{sm})^2+b_s^2+a_{0,s}^2\right\}}h_{sm+j}.
\]

If \(h_{sm+1}=\cdots=h_{(s+1)m-1}=0\), then \(\kappa_1=O(t^{m-1})\) and
\begin{equation}\label{eq:ch5-4}
\kappa_{1,m-1}
=\frac{m\left\{\begin{aligned}
&(s+1)b_s(s!h_{sm})^2\\
&+(s!h_{sm})(b_sb_{s+1}+a_{0,s}a_{0,s+1})\\
&-(s+1)s!(b_s^2+a_{0,s}^2)h_{(s+1)m}
\end{aligned}\right\}}
{s\left\{(s!h_{sm})^2+b_s^2+a_{0,s}^2\right\}\sqrt{b_s^2+a_{0,s}^2}}.
\end{equation}
In this case,
\[
\begin{aligned}
\langle\gamma(t),\boldsymbol b(0)\rangle
={}&\frac{\sqrt{(s!h_{sm})^2+b_s^2+a_{0,s}^2}}
{(s-1)!(s+1)m}\kappa_{1,m-1}t^{(s+1)m}\\
&+O(t^{(s+1)m+1}).
\end{aligned}
\]
Hence
\[
\kappa_{1,m-1}=0
\quad\Longleftrightarrow\quad
\langle\gamma(t),\boldsymbol b(0)\rangle=O(t^{(s+1)m+1}).
\]

\subsection{Self-intersection curves and contours}
\subsubsection{The self-intersection curve and normal curvature}
Throughout the rest of this section, assume that \(a_{0,s}\ne0\).

\begin{thm}\label{ch5:3}
The following assertions hold.
\begin{enumerate}
\item If \(s\) is odd, then \(Y\) is injective in a neighborhood of the origin.
\item If \(s\) is even, the closure of the preimage of the double points is a single smooth curve-germ given by
\begin{equation}\label{eq:ch5-5}
u=\frac{b_sa_{0,s+1}-a_{0,s}b_{s+1}}{a_{0,s}(s+1)!}v^s+O(v^{s+1}).
\end{equation}
In this case, \(\gamma\) and the self-intersection curve have the same limiting tangent line if and only if \(\kappa_{2,m-1}=0\).
\end{enumerate}
\end{thm}

\begin{proof}
We use the divided differences of Section~\ref{sec:pre}. Since the partial derivative of \([p]\) with respect to \(u\) equals one at the origin, we may solve \([p]=0\) uniquely for \(u\). After substitution into \([q]\), all terms of degree less than \(s-1\) vanish, and the sum of the terms of degree \(s-1\) is
\[
\frac{a_{0,s}}{s!}\left(v^{s-1}+v^{s-2}w+\cdots+w^{s-1}\right).
\]

If \(s\) is odd, the expression in parentheses is positive away from the origin. Hence no two distinct points in a sufficiently small neighborhood of the origin have the same image.

If \(s\) is even, this expression vanishes only on the line \(w=-v\). Substituting \(w=vz\) and dividing by \(v^{s-1}\) gives a simple root at \(z=-1\) when \(v=0\). Thus the implicit function theorem uniquely determines the other point with the same image. Comparing coefficients gives
\[
w=-v-\frac{2a_{0,s+1}}{s(s+1)a_{0,s}}v^2+O(v^3)
\]
and
\[
u=\frac{b_sa_{0,s+1}-a_{0,s}b_{s+1}}{a_{0,s}(s+1)!}v^s+O(v^{s+1}).
\]

Consequently, the limiting tangent lines coincide if and only if
\[
h_{sm}=\frac{b_sa_{0,s+1}-a_{0,s}b_{s+1}}{a_{0,s}(s+1)!}.
\]
By \eqref{eq:ch5-2}, this is equivalent to \(\kappa_{2,m-1}=0\).
\end{proof}

\newpage
When \(s\) is odd, there is still a direction in which \(\kappa_{2,m-1}=0\), although there is no self-intersection curve.

\begin{figure}[!htb]
\centering
\includegraphics[width=.86\linewidth]{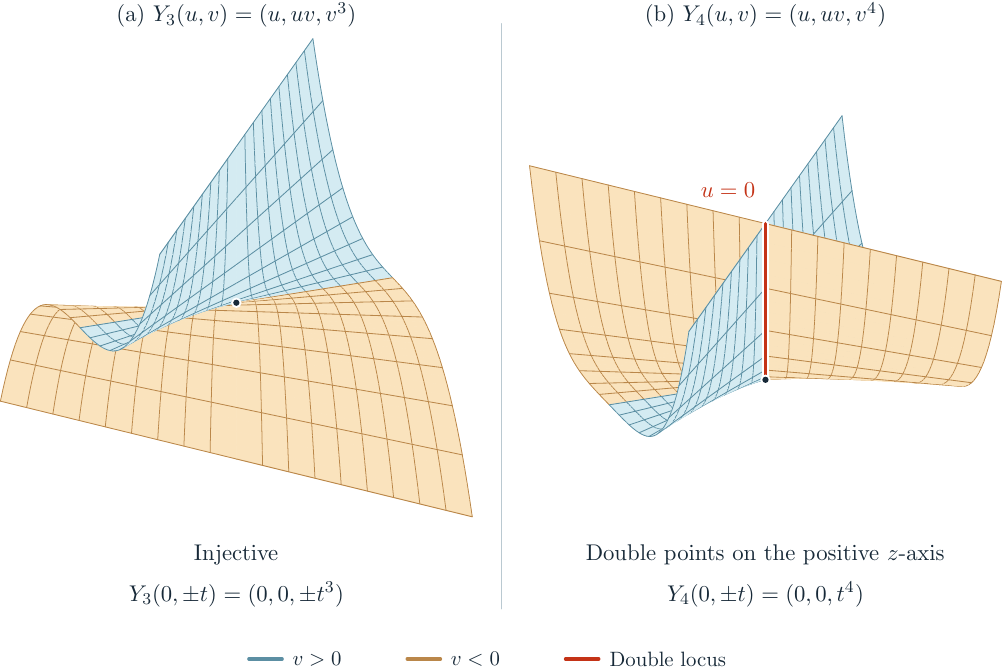}
\caption{\small The same projection of \(Y_3\) and \(Y_4\). The two halves of the \(v\)-axis map to opposite rays for \(s=3\) and to the same ray for \(s=4\). Only the red ray, excluding its endpoint, consists of double points.}
\label{fig:parity}
\end{figure}

For \(Y_s(u,v)=(u,uv,v^s)\), the first two coordinates determine \(u,v\) whenever \(u\ne0\). On \(u=0\), equality of the images of \(t\) and \(-t\) for \(t>0\) depends only on the parity of \(s\) (Figure~\ref{fig:parity}).

\subsubsection{Approximate contours and tangent directions of contours}
\begin{thm}\label{ch5:4}
The curve \(\gamma\) is an \(m\)-th order approximate contour in the direction of \(\boldsymbol b(0)\) if and only if \(\kappa_{3,m-1}=0\). Equivalently, this holds if and only if
\begin{equation}\label{eq:ch5-6}
a_{0,s}(s!h_{sm})^2 -(s!h_{sm})(b_sa_{0,s+1}-a_{0,s}b_{s+1}) -s a_{0,s}(b_s^2+a_{0,s}^2)=0.
\end{equation}

This equation has two distinct nonzero real roots. For each root, there is a unique contour in the corresponding direction \(\boldsymbol b(0)\) near the origin. Its limiting tangent line coincides with that of \(\gamma\).
\end{thm}

\begin{proof}
Applying \eqref{eq:common-contour-order} with \(d=m\) and using \eqref{eq:ch5-3} gives the approximate contour condition.

In the variable \(s!h_{sm}\), the product of the two roots of \eqref{eq:ch5-6} is \(-s(b_s^2+a_{0,s}^2)<0\). Hence the roots are real, distinct, and nonzero.

The contour equation in the direction of \(\boldsymbol b(0)\) is
\[
-(b_s^2+a_{0,s}^2)(p_uq_v-q_up_v)  +(s!h_{sm})(a_{0,s}p_v-b_sq_v)=0.
\]
At the origin, the partial derivative of the left-hand side with respect to \(u\) is \((s!h_{sm})a_{0,s}\ne0\). By the implicit function theorem, the preimage of the contour is given by a unique smooth function \(u(v)\). The coefficient of \(v^s\) in \(u(v)\) equals \(h_{sm}\) if and only if \eqref{eq:ch5-6} holds.
\end{proof}

\begin{cor}\label{ch5:5}
Let \(\alpha\) be the acute angle between the two limiting tangent lines obtained in Theorem~\ref{ch5:4}. Then
\[
\cos\alpha
=\frac{s-1}{\sqrt{\displaystyle
(s+1)^2+\frac{(b_sa_{0,s+1}-a_{0,s}b_{s+1})^2}
{a_{0,s}^2(b_s^2+a_{0,s}^2)}}}.
\]
In particular, these lines are not orthogonal.
\end{cor}

\begin{proof}
Choose direction vectors for the two limiting tangent lines so that their last two components are \((b_s,a_{0,s})\). The product of their first components is \(-s(b_s^2+a_{0,s}^2)\), so their inner product is \(-(s-1)(b_s^2+a_{0,s}^2)\). Computing the product of their lengths from the sum and product of the roots gives the formula.
\end{proof}

\section{Lines of curvature through corank-one singular points}\label{sec:lines}

We first determine possible tangent directions of lines of curvature by setting the relevant coefficients of \(\kappa_3\) equal to zero. We then solve \(\kappa_3=0\) for Whitney umbrellas and for \(X\) and \(Y\) in Sections~\ref{sec:X} and~\ref{sec:Y}. Uniqueness is understood for the given source parametrizations.

\subsection{Whitney umbrellas}\label{sec:wu-principal}
For the normal form and the curvature functions of a Whitney umbrella, see \cite{West,BW,Hayashi}. We write
\begin{equation}\label{eq:normal-W}
W(u,v)=\left(u,\,uv+\sum_{j=3}^{J}\frac{b_j}{j!}v^j+R_p(u,v),\,\sum_{2\le i+j\le J}\frac{a_{ij}}{i!j!}u^iv^j+R_q(u,v)\right),
\end{equation}
where \(J\ge4\), \(a_{02}\ne0\) and \(R_p,R_q\in\mathfrak m^{J+1}\).
Here, \(\mathfrak m^j\) denotes the set of function-germs whose Taylor coefficients of degree less than \(j\) all vanish.
Write \(W=(u,p,q)\) and \(a=a_{02}\). For \(c(t)=(h(t),t^m)\) with \(h(t)=h_{2m}t^{2m}+O(t^{2m+1})\), the condition \(\kappa_{3,m-1}=0\) is equivalent to
\[
 2h_{2m}^2+b_3h_{2m}-a_{02}^2=0
\]
by \cite{Hayashi}. The corresponding lines of curvature and their coefficients were studied in \cite[Section~2.2]{Tari}. We give a proof using the Darboux frame, since the same argument is used for \(X\) and \(Y\) below.

\begin{prop}\label{wu:10}
Let \(c(v)=(h(v),v)\) with \(h(v)=O(v^2)\). There are exactly two smooth function-germs \(h\) for which \(\gamma=W\circ c\) is a line of curvature on the regular part. The coefficients \(h_2^\pm\) are given by
\[
h_2^\pm=\frac{-b_3\pm\sqrt{b_3^2+8a_{02}^2}}4.
\]
\end{prop}

\begin{proof}
Write \(h(v)=v^2z(v)/2\). Treating \(z\) and \(w\) as independent variables, set
\[
E(v,z,w)=\left(z+\frac w2\right)W_u+\frac{W_v}{v},\qquad
N(v,z)=\frac{W_u\times W_v}{v},
\]
where all derivatives of \(W\) on the right-hand side are evaluated at \((u,v)=\left(\frac{v^2z}{2},v\right)\). Both \(E\) and \(N\) extend smoothly across \(v=0\), with
\[
E(0,z,w)=(z+w/2,0,a),\qquad N(0,z)=(0,-a,0).
\]
Taking \(w=vz'(v)\), we have
\[
\gamma'=vE,\qquad (W_u\times W_v)\circ c=vN.
\]

Since \(N(0,z)\) is independent of \(z\), we may write \(N_z=vM\) for a smooth function \(M\). Along the curve we therefore have \(\frac{dN}{dv}=N_v+wM\). If we set
\[
\mathcal F(v,z,w)=-2\langle N_v+wM,N\times E\rangle,
\]
the equation for a line of curvature becomes \(\mathcal F(v,z,vz')=0\).

The normal form gives
\[
N(v,z)=(0,-a,0)
+v\left(a,-\frac{a_{11}z+a_{03}}2,\frac{z+b_3}2\right)+O(v^2),
\]
from which we obtain
\[
\mathcal F(0,z,w)
=a\left\{2a^2-\left(z+\frac w2\right)(z+w+b_3)\right\}.
\]
For any smooth solution \(z(v)\), we have \(vz'(v)\to0\) as \(v\to0\). Thus \(z_0=z(0)\) satisfies \(z_0^2+b_3z_0-2a^2=0\). This equation has two distinct nonzero real roots.

For each root \(z_0\), we have
\[
\mathcal F_w(0,z_0,0)=-\frac{a(z_0^2+a^2)}{z_0}\ne0.
\]
By the implicit function theorem, the equation for a line of curvature can be written near \((0,z_0)\) as
\[
vz'=G(v,z),\qquad G(0,z_0)=0.
\]
Moreover,
\[
G_z(0,z_0)
=-\frac{\mathcal F_z(0,z_0,0)}{\mathcal F_w(0,z_0,0)}
=-\frac{z_0^2+2a^2}{z_0^2+a^2}<0.
\]

We now show that there is a unique smooth solution with \(z(0)=z_0\). Put
\[
 \mu=G_z(0,z_0)<0,\qquad y=z-z_0,\qquad
 f(v,y)=G(v,z_0+y)-\mu y.
\]
Then \(f(0,0)=f_y(0,0)=0\), and the equation becomes
\[
 vy'=\mu y+f(v,y),\qquad y(0)=0.
\]
Suppose first that \(y\) is a smooth solution. For \(0<s\le1\) and \(v\ne0\), we have
\[
 \frac{d}{ds}\bigl(s^{-\mu}y(sv)\bigr)
 =s^{-\mu-1}f(sv,y(sv)).
\]
Since \(\mu<0\) and \(y\) is continuous at the origin, \(s^{-\mu}y(sv)\to0\) as \(s\to0^+\). Integrating with respect to \(s\), we obtain
\begin{equation}\label{eq:curv-integral}
 y(v)=\int_0^1s^{-\mu-1}f(sv,y(sv))\,ds.
\end{equation}
This equality also holds at \(v=0\).

Choose a sufficiently small rectangle about \((0,0)\) on which \(|f_y|\le\varepsilon<-\mu\), and take \(b>0\) so that \([-\delta,\delta]\times[-b,b]\) is contained in the rectangle for sufficiently small \(\delta>0\).
For continuous functions \(y\) on \([-\delta,\delta]\) satisfying \(y(0)=0\) and \(\|y\|_\infty\le b\), define
\[
 (\mathcal Ty)(v)=\int_0^1s^{-\mu-1}f(sv,y(sv))\,ds.
\]
Since \(f(0,0)=0\), we have \((\mathcal Ty)(0)=0\). Moreover,
\[
 \|\mathcal Ty\|_\infty
 \le\frac{\sup_{|v|\le\delta}|f(v,0)|+\varepsilon b}{-\mu}.
\]
For sufficiently small \(\delta\), the right-hand side is at most \(b\). Thus \(\mathcal T\) maps the above closed set of continuous functions into itself. For any two functions \(y\) and \(\widetilde y\) in this set, we have
\[
 \|\mathcal Ty-\mathcal T\widetilde y\|_\infty
 \le\frac{\varepsilon}{-\mu}\|y-\widetilde y\|_\infty.
\]
Since \(\varepsilon/(-\mu)<1\), the contraction mapping theorem gives a unique continuous fixed point \(y\) of \(\mathcal T\).

We next show that this fixed point is smooth. Set \(y_0=0\) and \(y_{n+1}=\mathcal Ty_n\). Each \(y_n\) is smooth, and \(y_n\) converges uniformly to \(y\).
Let \(r\ge1\), and suppose that \(y_n\) converges in \(C^{r-1}\). Differentiating the integral formula \(r\) times with respect to \(v\), we obtain
\[
\begin{aligned}
 y_{n+1}^{(r)}(v)
 ={}&\int_0^1s^{r-\mu-1}
 f_y(sv,y_n(sv))\,y_n^{(r)}(sv)\,ds\\
 &+R_{r,n}(v).
\end{aligned}
\]
Here \(R_{r,n}\) consists of the remaining integral terms, which involve only partial derivatives of \(f\) and derivatives of \(y_n\) of orders at most \(r-1\), with the same integrable weight \(s^{r-\mu-1}\). By the induction hypothesis, \(R_{r,n}\) converges uniformly to a continuous function \(R_r\).

Let \(A_{r,n}\) denote the linear integral operator acting on \(y_n^{(r)}\) on the right-hand side. Then
\[
 \|A_{r,n}\|\le\frac{\varepsilon}{r-\mu}<1.
\]
Since \(y_n\) converges uniformly to \(y\), the operators \(A_{r,n}\) converge in operator norm to a linear operator \(A_r\) with the same bound. The equation \(\eta=A_r\eta+R_r\) has a unique continuous solution \(\eta\), and we have
\[
\begin{aligned}
 \|y_{n+1}^{(r)}-\eta\|_\infty
 \le{}&\frac{\varepsilon}{r-\mu}\|y_n^{(r)}-\eta\|_\infty\\
 &+\|(A_{r,n}-A_r)\eta\|_\infty
 +\|R_{r,n}-R_r\|_\infty.
\end{aligned}
\]
The last two terms tend to zero. Since \(\varepsilon/(r-\mu)<1\), it follows that \(y_n^{(r)}\) converges uniformly to \(\eta\). Hence \(y_n\) converges in \(C^r\). By induction, \(y\) is of class \(C^\infty\).

Finally, differentiating \eqref{eq:curv-integral} with respect to \(v\) and integrating by parts with respect to \(s\), we obtain
\[
\begin{aligned}
 vy'(v)
 &=\int_0^1s^{-\mu}\frac{d}{ds}f(sv,y(sv))\,ds\\
 &=f(v,y(v))+\mu\int_0^1s^{-\mu-1}f(sv,y(sv))\,ds\\
 &=f(v,y(v))+\mu y(v).
\end{aligned}
\]
Here the boundary term at \(s=0\) vanishes since \(\mu<0\) and \(f(sv,y(sv))\) is bounded. Thus \(z=z_0+y\) satisfies \(vz'=G(v,z)\). Conversely, every smooth solution with \(z(0)=z_0\) satisfies \eqref{eq:curv-integral} and, after restricting to a sufficiently small common interval, belongs to the closed set used above. The same contraction estimate on that interval gives uniqueness of the solution germ.

Since \(E(0,z_0,0)\) and \(N(0,z_0)\) are nonzero, both remain nonzero along this solution near the origin. Hence \(W\circ c\) is a regular curve on the regular part of \(W\) for \(v\ne0\), and \(\mathcal F(v,z,vz')=0\) gives \(\kappa_3=0\) there. Each root \(z_0\) therefore gives a unique line of curvature with coefficient \(h_2=z_0/2\), proving the assertion.
\end{proof}

Proposition~\ref{wu:10} agrees with the result of Tari \cite[p.~242]{Tari}. In his parametrization~\cite[(3)]{Tari}, the coefficients \(\alpha_i\) of the two curves \(x=\alpha_i y^2+O(y^3)\) satisfy
\[
 \alpha_i^2+3p_3\alpha_i-2=0.
\]
In our notation, his parametrization corresponds to \(a_{02}=2\) and \(b_3=6p_3\). Substituting these into the equation for \(h_2\) gives
\[
 h_2^2+3p_3h_2-2=0,
\]
which agrees with his equation. The proof above gives the result using the Darboux frame and a singular differential equation.

The same argument applies when \(v=t^m\). Indeed, setting \(u=t^{2m}Z(t)/2\) gives \(w=tZ'(t)/m\) in the preceding proof. Thus, near each root \(z_0\), we obtain
\[
tZ'=mG(t^m,Z),\qquad Z(0)=z_0.
\]
At the initial point \((0,z_0)\), the partial derivative of the right-hand side with respect to \(Z\) is \(mG_z(0,z_0)<0\). The same integral equation argument as in the proof of Proposition~\ref{wu:10}, applied to the smooth function \(mG(t^m,Z)\), gives a unique smooth solution germ. Since \(Z(t)=z(t^m)\) satisfies this equation, where \(z\) is the solution in the parameter \(v\), it is the unique solution.

\begin{cor}\label{wu:11}
Let \(\alpha\) be the acute angle between the limiting tangent lines to the images of the two lines of curvature. Then
\[
\cos\alpha=\frac{|a_{02}|}{\sqrt{9a_{02}^2+b_3^2}}.
\]
\end{cor}

\begin{proof}
Set \(z_\pm=2h_2^\pm\). The two limiting tangent lines are spanned by \((z_\pm,0,a)\), respectively. Since \(z_++z_-=-b_3,\; z_+z_-=-2a^2\), we have
\[
\langle(z_+,0,a),(z_-,0,a)\rangle=-a^2
\]
and
\[
(z_+^2+a^2)(z_-^2+a^2)=9a^4+a^2b_3^2.
\]
The formula follows.
\end{proof}

\subsection{Singular points of \texorpdfstring{\((u,v^2,0)\)}{(u,v squared,0)} type}
For \(X\) in Section~\ref{sec:X}, consider \(c(t)=(t^{2m}z(t),t^m)\).

\subsubsection{The case \texorpdfstring{\(a_{03}\ne0\)}{of nonzero a03}}
When \(a_{03}\ne0\), the expression for \(\kappa_{3,m-1}\) shows that \(h_{2m}=0\) is the only possible direction for a line of curvature in this family. As in Section~\ref{sec:wu-principal}, there is a unique line of curvature in this direction. To see this, set \(u=v^2z\) and treat \(w=vz'\) as an independent variable. Define
\[
E=(2z+w)X_u+X_v/v,\qquad N=(X_u\times X_v)/v
\]
by evaluating the right-hand sides at \((v^2z,v)\). Both functions extend smoothly across \(v=0\). The normal form gives
\[
E(0,z,w)=(2z+w,1,0),\qquad N=(0,-a_{03}v/2,1)+O(v^2).
\]
In particular, \(N_z=O(v^2)\), so the equation for lines of curvature
\[
H(v,z,w)=\langle N_v+(w/v)N_z,N\times E\rangle=0
\]
extends smoothly across \(v=0\), with \(H(0,z,w)=-a_{03}(2z+w)/2\). Hence \(H_w(0,0,0)\ne0\). Solving for \(w=G(v,z)\) gives \(G(0,0)=0\) and \(G_z(0,0)=-2\). Since \(G_z(0,0)<0\), the same integral equation argument as in the proof of Proposition~\ref{wu:10} gives a unique smooth solution germ with \(z(0)=0\). The change of variables in Section~\ref{sec:wu-principal} also gives uniqueness when \(v=t^m\).

\subsubsection{The case \texorpdfstring{\(a_{03}=0\)}{a03 = 0}}
The possible values of \(z(0)\) now satisfy the approximate contour equation \eqref{eq:ch4-8}.

\begin{prop}\label{ch4:6}
Let \(m\ge1\), and suppose that \(h_{2m}\) is a simple root of \eqref{eq:ch4-8}. There is a unique smooth function-germ \(z\) with \(z(0)=h_{2m}\) such that the curve \(\gamma=X\circ c\) is a line of curvature on the regular part, where \(c(t)=(t^{2m}z(t),t^m)\).
\end{prop}

\begin{proof}
We first use the parameter \(v\) and put \(u=v^2z(v)\). As in the case \(a_{03}\ne0\), treating \(z\) and \(w\) as independent variables, we set
\[
 E(v,z,w)=(2z+w)X_u+\frac{X_v}{v},\qquad
 N(v,z)=\frac{X_u\times X_v}{v},
\]
where all derivatives of \(X\) are evaluated at \((v^2z,v)\). Since \(X_v(v^2z,v)\) is divisible by \(v\), both functions extend smoothly across \(v=0\). Since \(a_{03}=0\), the normal form gives
\[
\begin{aligned}
 E(0,z,w)&=(2z+w,1,0),\\
 N(v,z)&=(0,0,1)
 -v^2\left(a_{20}z+\frac{a_{12}}2,
             a_{12}z+\frac{a_{04}}6,0\right)+O(v^3).
\end{aligned}
\]
In particular, \(N_v\) is divisible by \(v\), and \(N_z\) is divisible by \(v^2\), as smooth functions of \((v,z)\).

Taking \(w=vz'(v)\), we have \(\gamma'=vE\), and the derivative of \(N\) along the curve is \(N_v+(w/v)N_z\). Hence, for \(v\ne0\), the equation \(\kappa_3=0\) is equivalent to \(\mathcal F(v,z,vz')=0\), where
\[
 \mathcal F(v,z,w)
 =-\left\langle\frac{N_v}{v}+w\frac{N_z}{v^2},N\times E\right\rangle.
\]
By the divisibility above, \(\mathcal F\) extends smoothly across \(v=0\). Using the expansions of \(E\) and \(N\), we obtain
\[
 \mathcal F(0,z,w)
 =a_{12}\{(2z+w)^2-1\}
 +\left(\frac{a_{04}}3-a_{20}\right)(2z+w).
\]
Put
\[
 P(x)=a_{12}(x^2-1)+\left(\frac{a_{04}}3-a_{20}\right)x.
\]
Then \(\mathcal F(0,z,w)=P(2z+w)\), and \eqref{eq:ch4-8} is equivalent to \(P(2h_{2m})=0\).

Set \(z_0=h_{2m}\). Since \(z_0\) is a simple root of \eqref{eq:ch4-8}, we have
\[
 \mathcal F_w(0,z_0,0)=P'(2z_0)\ne0,\qquad
 \mathcal F_z(0,z_0,0)=2P'(2z_0).
\]
By the implicit function theorem, the equation for a line of curvature can be written as
\[
 vz'=G(v,z),\qquad G(0,z_0)=0.
\]
Moreover,
\[
 G_z(0,z_0)
 =-\frac{\mathcal F_z(0,z_0,0)}{\mathcal F_w(0,z_0,0)}
 =-2.
\]

Putting \(u=t^{2m}z(t)\) and \(v=t^m\), we have \(w=tz'(t)/m\) in the above formulas. Thus the equation becomes
\[
 tz'=mG(t^m,z),\qquad z(0)=z_0.
\]
The function on the right-hand side is smooth, vanishes at \((0,z_0)\), and has partial derivative \(-2m<0\) with respect to \(z\) at this point. Hence the same integral equation argument as in the proof of Proposition~\ref{wu:10} gives a unique smooth solution germ with \(z(0)=z_0\).
\end{proof}

If \eqref{eq:ch4-8} determines two distinct finite directions, the product of its two roots in the variable \(2h_{2m}\) is \(-1\). Hence the limiting tangent lines to the images of the corresponding lines of curvature are orthogonal.

\subsection{Singular points of \texorpdfstring{\((u,uv,0)\)}{(u,uv,0)} type}
Let \(Y\) and \(s\) be as in Section~\ref{sec:Y}, with \(a_{0,s}\ne0\).
\begin{prop}\label{ch5:6}
Let \(m\ge1\). For each root \(h_{sm}\) of \eqref{eq:ch5-6}, there is a unique smooth function-germ \(z\) with \(z(0)=s!h_{sm}\) such that the curve \(\gamma=Y\circ c\) is a line of curvature on the regular part, where \(c(t)=\left(\frac{t^{sm}z(t)}{s!},t^m\right)\).
\end{prop}

\begin{proof}
We first use the parameter \(v\) and put \(u=v^sz(v)/s!\). Put
\[
 a=a_{0,s},\qquad D=b_s^2+a^2,\qquad
 \Delta=b_sa_{0,s+1}-ab_{s+1}.
\]
Treating \(z\) and \(w\) as independent variables, we set
\[
\begin{aligned}
 E(v,z,w)&=(s-1)!\left(\frac{sz+w}{s!}Y_u+\frac{Y_v}{v^{s-1}}\right),\\
 N(v,z)&=(s-1)!\frac{Y_u\times Y_v}{v^{s-1}},
\end{aligned}
\]
where all derivatives of \(Y\) are evaluated at \((v^sz/s!,v)\). By the definition of \(s\) and the assumption \(J\ge s+3\), \(Y_v(v^sz/s!,v)\) is divisible by \(v^{s-1}\). Thus both functions extend smoothly across \(v=0\).

The normal form of \(Y\) gives
\[
\begin{aligned}
 E(0,z,w)&=(z+w/s,b_s,a),\\
 N(v,z)&=(0,-a,b_s)
 +v\left(a,-\frac{a_{0,s+1}}s,\frac{b_{s+1}+z}s\right)
 +O(v^2).
\end{aligned}
\]
Since \(N(0,z)\) is independent of \(z\), we may write \(N_z=vM\) for a smooth function \(M\). Taking \(w=vz'(v)\), the derivative of \(N\) along the curve is \(N_v+wM\). Moreover,
\[
 \gamma'=\frac{v^{s-1}}{(s-1)!}E,\qquad
 (Y_u\times Y_v)\circ c=\frac{v^{s-1}}{(s-1)!}N.
\]
Hence, for \(v\ne0\), the equation \(\kappa_3=0\) is equivalent to \(\mathcal F(v,z,vz')=0\), where
\[
 \mathcal F(v,z,w)=-s\langle N_v+wM,N\times E\rangle.
\]
From the above expansions, we obtain
\[
 \mathcal F(0,z,w)
 =saD+\left(z+\frac ws\right)\{\Delta-a(z+w)\}.
\]

Set \(z_0=s!h_{sm}\). By \eqref{eq:ch5-6}, we have
\[
 saD+z_0(\Delta-az_0)=0.
\]
Since \(a\ne0\) and \(D>0\), we have \(z_0\ne0\). Differentiating \(\mathcal F\), and using \(\Delta-az_0=-saD/z_0\), we obtain
\[
\begin{aligned}
 \mathcal F_w(0,z_0,0)
 &=\frac{\Delta-az_0}{s}-az_0
 =-\frac{a(z_0^2+D)}{z_0}\ne0,\\
 \mathcal F_z(0,z_0,0)
 &=\Delta-2az_0
 =-\frac{a(z_0^2+sD)}{z_0}.
\end{aligned}
\]
By the implicit function theorem, the equation for a line of curvature can be written as
\[
 vz'=G(v,z),\qquad G(0,z_0)=0,
\]
with
\[
 G_z(0,z_0)
 =-\frac{\mathcal F_z(0,z_0,0)}{\mathcal F_w(0,z_0,0)}
 =-\frac{z_0^2+sD}{z_0^2+D}<0.
\]

Putting \(u=t^{sm}z(t)/s!\) and \(v=t^m\), we have \(w=tz'(t)/m\) in the above formulas. Thus the equation becomes
\[
 tz'=mG(t^m,z),\qquad z(0)=z_0.
\]
Since the partial derivative of the right-hand side with respect to \(z\) at \((0,z_0)\) is
\[
 -m\frac{z_0^2+sD}{z_0^2+D}<0,
\]
and \(mG(t^m,z)\) is smooth and vanishes at \((0,z_0)\), the same integral equation argument as in the proof of Proposition~\ref{wu:10} gives a unique smooth solution germ with \(z(0)=z_0\).
\end{proof}

By Theorem~\ref{ch5:4}, the equation for the tangent directions has two distinct nonzero real roots. Thus there are exactly two lines of curvature of the stated form. The limiting tangent line to the image of each line of curvature coincides with that of the corresponding contour. Hence Corollary~\ref{ch5:5} gives the acute angle between the limiting tangent lines to the images of the two lines of curvature.

\begin{figure}[!htbp]
\centering
\includegraphics[width=1\linewidth]{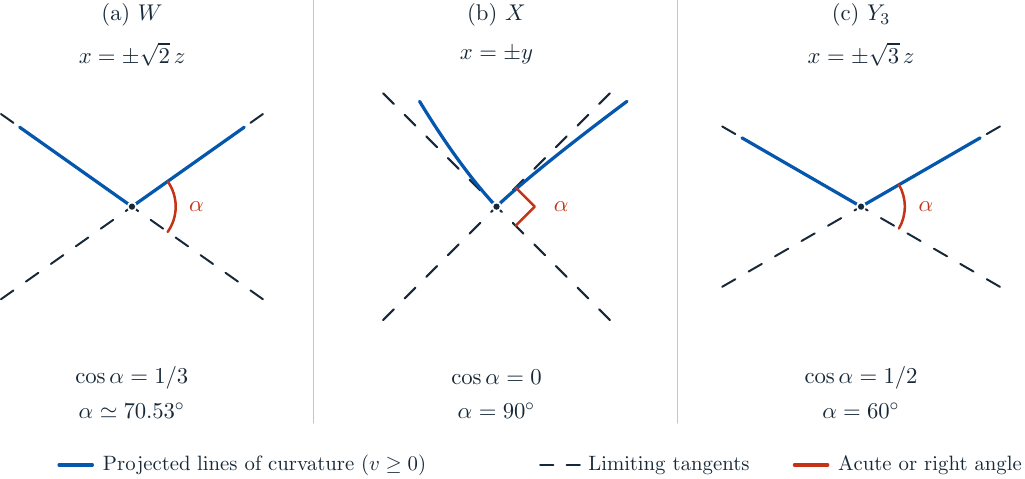}
\caption{\small Limiting angles for (a) \(W=(u,uv,v^2/2)\), (b) \(X=(u,v^2/2,uv^2/2+u^2v)\) and (c) \(Y_3=(u,uv,v^3)\). We use equal scales in the \(xz\)-plane in (a), (c) and in the \(xy\)-plane in (b). The blue curves in (b) are computed numerically.}
\label{fig:angles}
\end{figure}

Figure~\ref{fig:angles} compares the limiting lines for three models. In (a) and (c) the two displayed rays form an obtuse angle. Extending one ray through the origin gives the smaller angle between the lines.

\subsection{Lines of curvature, contours and plane sections}
The following proposition applies to all three types.
\begin{prop}\label{wu:common-principal}
Suppose that a smooth Darboux frame is defined along a curve \(\gamma\) through the origin. Assume that on the regular part away from the origin, \(\gamma\) is a line of curvature and \(\kappa_2\ne0\). Then the following conditions are equivalent.
\begin{enumerate}
\item On the regular part, \(\gamma\) lies on the contour in the direction of \(\boldsymbol b(0)\).
\item On the regular part, \(\gamma\) is a geodesic.
\item The curve \(\gamma\) lies in the plane \(\boldsymbol b(0)^\perp\).
\end{enumerate}
\end{prop}

\begin{proof}
Set \(\boldsymbol a=\boldsymbol b(0)\). Along a line of curvature, we have
\(\boldsymbol n'=-\kappa_2\boldsymbol e\) and \(\boldsymbol b'=-\kappa_1\boldsymbol e\).
Under condition 1, \(\langle\boldsymbol n,\boldsymbol a\rangle\equiv0\). Differentiating and using \(\kappa_2\ne0\) gives \(\langle\boldsymbol e,\boldsymbol a\rangle=0\). Continuity and the orientation at the origin give \(\boldsymbol b=\boldsymbol a\). Hence \(\kappa_1=0\), proving condition 2.
Under condition 2, \(\boldsymbol b\) is constant. Thus \(\langle\gamma',\boldsymbol a\rangle=0\), and \(\gamma(0)=0\) gives condition 3.
Under condition 3, \(\langle\boldsymbol e,\boldsymbol a\rangle=0\), so \(\langle\boldsymbol n,\boldsymbol a\rangle'=0\). This inner product vanishes at the origin, which proves condition 1.
\end{proof}

For \(W\), each line of curvature in Proposition~\ref{wu:10} satisfies \(\kappa_3\equiv0\). Since \(\kappa_{2,m-1}\) and \(\kappa_{3,m-1}\) cannot vanish simultaneously \cite{Hayashi}, Proposition~\ref{wu:common-principal} applies.

\subsubsection{Plane sections of \texorpdfstring{\(X\)}{X}}
Assume \(a_{03}=0\). For a line of curvature in Proposition~\ref{ch4:6} with nonzero limiting normal curvature, \(\kappa_2(t)\ne0\) for sufficiently small \(t\ne0\). If \(a_{20}-2h_{2m}a_{12}\ne0\), the conditions in Proposition~\ref{wu:common-principal} are also equivalent to coincidence with the unique contour of Theorem~\ref{ch4:5} in the parametrization \(v=t^m\).

We compare the line of curvature with the section by the plane \(\boldsymbol b(0)^\perp\). Write the line of curvature in the source as \((h(t),t^m)\). Its equation gives
\[
h(t)=h_{2m}t^{2m}+h_{3m}t^{3m}+h_{4m}t^{4m}+O(t^{5m}).
\]
The preimage of the plane section is parametrized by
\[
u=h_{2m}t^{2m}+b_2h_{2m}^3t^{4m}+O(t^{5m}),\qquad v=t^m.
\]

By \eqref{eq:ch4-5}, we have
\[
\kappa_{1,m-1}=-\frac{3m h_{3m}}{1+4h_{2m}^2}.
\]
Thus the two source curves agree through order \(3m\) if and only if \(\kappa_{1,m-1}=0\).

If the curves agree through order \(3m\), then \eqref{eq:ch4-6} gives
\[
\kappa_{1,2m-1}
=-\frac{8m}{1+4h_{2m}^2}\left(h_{4m}-b_2h_{2m}^3\right).
\]
Hence they agree through order \(4m\) if and only if \(\kappa_{1,2m-1}=0\).

\subsubsection{Plane sections of \texorpdfstring{\(Y\)}{Y}}
For each line of curvature in Proposition~\ref{ch5:6}, the coefficients in \eqref{eq:ch5-2} and \eqref{eq:ch5-3} cannot both vanish. Thus \(\kappa_{2,m-1}\ne0\), and Proposition~\ref{wu:common-principal} applies. In this case the contour is uniquely determined by Theorem~\ref{ch5:4}.

We compare the line of curvature with the section by the plane \(\boldsymbol b(0)^\perp\). Write the line of curvature in the source as \((h(t),t^m)\). By existence and uniqueness, we have
\[
h(t)=h_{sm}t^{sm}+h_{(s+1)m}t^{(s+1)m}+O(t^{(s+2)m}).
\]

The plane section is given by
\[
-(b_s^2+a_{0,s}^2)u
+(s!h_{sm})(b_sp(u,v)+a_{0,s}q(u,v))=0.
\]
Since the partial derivative of the left-hand side with respect to \(u\) is nonzero at the origin, the preimage of the section is uniquely determined and has the expansion
\[
\begin{aligned}
u={}&h_{sm}t^{sm}\\
&+\left\{\frac{s!b_sh_{sm}^2}{b_s^2+a_{0,s}^2}
+\frac{h_{sm}(b_sb_{s+1}+a_{0,s}a_{0,s+1})}
{(s+1)(b_s^2+a_{0,s}^2)}\right\}t^{(s+1)m}\\
&+O(t^{(s+2)m}),\qquad v=t^m.
\end{aligned}
\]

By \eqref{eq:ch5-4}, the line of curvature and the plane section agree through order \((s+1)m\) if and only if \(\kappa_{1,m-1}=0\). In this case, \(\kappa_{2,m-1}\ne0\), so the limiting osculating plane of \(\gamma\) coincides with \(\boldsymbol b(0)^\perp\).

\begin{figure}[!htbp]
\centering
\includegraphics[width=.96\linewidth]{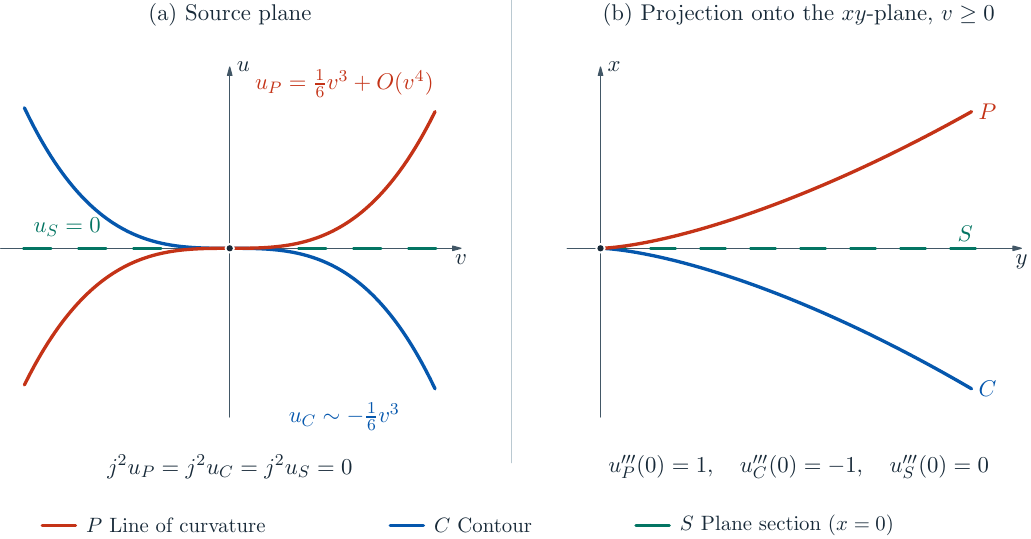}
\caption{\small The line of curvature \(P\), contour \(C\) and plane section \(S\). The section also gives the self-intersection curve. The vertical coordinate is magnified in both panels. The contour satisfies \(u+v^3/6+3u^2v=0\) for \(v\ne0\). Only \(P\) is obtained by numerical integration.}
\label{fig:jets}
\end{figure}

Returning to the \((u,v^2,0)\) case, consider \(X=(u,v^2/2,u^2/2+v^4/4+uv^3/6+u^3v)\) as in Example~\ref{ex:contact}. Here \(q_v(u,0)=u^3\), so this germ is not frontal. Figure~\ref{fig:jets} compares the line of curvature with \(h_2=0\), the contour in the \(x\)-direction and the section by \(x=0\). The three curves have the same \(2\)-jet in the source but different \(3\)-jets.

\newpage

\section{Support functions along curves through singular points}\label{ch:developables}
\subsection{Support functions and their derivatives}

Let \(\gamma\) be a curve with a smooth Darboux frame \(\{e,b,n\}\) as in Section~\ref{sec:pre}. Write \(\gamma'=Ve\). We allow \(V(0)=0\). For a unit vector field \(w\) along \(\gamma\), put
\[
 G_w(t,x)=\langle x-\gamma(t),w(t)\rangle,\qquad
 g_{w,x_0}(t)=G_w(t,x_0)\quad (x,x_0\in\mathbb R^3).
\]
We consider \(G_n\) and \(G_b\) as in \cite[Appendix~A]{IST2017}. Putting \(E=g_{e,x_0}\), \(B=g_{b,x_0}\) and \(N=g_{n,x_0}\), we have
\begin{equation}\label{eq:three}
 E'=-V+\kappa_1B+\kappa_2N,\quad
 B'=-\kappa_1E+\kappa_3N,\quad N'=-\kappa_2E-\kappa_3B.
\end{equation}

For \(G_n\) we assume that \((\kappa_2,\kappa_3)\) is of finite multiplicity at the origin, and for \(G_b\) we make the same assumption on \((\kappa_1,\kappa_3)\). Namely, we write
\[
 (\kappa_2,\kappa_3)=t^{m_o}(a_o,b_o),\qquad
 (\kappa_1,\kappa_3)=t^{m_n}(a_n,b_n),
 \qquad R_i=\sqrt{a_i^2+b_i^2},
\]
where \(m_i\ge0\) and \(R_i(0)\ne0\) for the pair under consideration. We allow \(m_i=0\) and require only the corresponding assumption when we consider one support function.

Set
\[
\begin{aligned}
 \xi_o&=(b_oe-a_ob)/R_o,& \xi_{o,d}&=(a_oe+b_ob)/R_o,& \nu_o&=n,\\
 \xi_n&=(b_ne+a_nn)/R_n,& \xi_{n,d}&=(-a_ne+b_nn)/R_n,& \nu_n&=-b.
\end{aligned}
\]
Then \(\nu_i=\xi_i\times\xi_{i,d}\). We use \(G_{\nu_n}=-G_b\) to treat both cases in the same way. By \eqref{eq:three},
\begin{equation}\label{eq:first}
 g_{\nu_i,x_0}'=-t^{m_i}R_i\langle x_0-\gamma,\xi_{i,d}\rangle.
\end{equation}

\begin{prop}\label{prop:ruling}
For any \(x_0\), we have \(g_{\nu_i,x_0}^{(j)}(0)=0\) for \(1\le j\le m_i\). Moreover,
\[
 g_{\nu_i,x_0}^{(j)}(0)=0\quad(0\le j\le m_i+1)
 \quad\Longleftrightarrow\quad x_0=\gamma(0)+u\xi_i(0)
 \quad\text{for some }u\in\mathbb R.
\]
\end{prop}
\begin{proof}
By \eqref{eq:first}, the derivative of order \(m_i+1\) at the origin is
\(-m_i!R_i(0)\langle x_0-\gamma(0),\xi_{i,d}(0)\rangle\).
The assertion follows since \(R_i(0)\ne0\).
\end{proof}

\subsection{The rulings and the striction curves}
Proposition~\ref{prop:ruling} gives the ruling at the origin even when \(\nu_i'(0)=0\). We thus obtain the osculating and normal developables
\[
 D_o(t,u)=\gamma(t)+u\xi_o(t),\qquad D_n(t,u)=\gamma(t)+u\xi_n(t),
\]
respectively (cf.~\cite{IO,HI,IST2017,Hayashi}). Dropping the subscript \(i\), we have
\begin{equation}\label{eq:devframe}
\begin{aligned}
 \gamma'&=p\xi+q\xi_d,&\xi'&=\delta\xi_d,\\
 \xi_d'&=-\delta\xi+\rho\nu,&\nu'&=-\rho\xi_d.
\end{aligned}
\end{equation}
Thus the tangent plane at a regular point is perpendicular to \(\nu(t)\). Direct calculation gives
\begin{equation}\label{eq:inv}
\begin{aligned}
 \delta_o&=\kappa_1+\frac{a_ob_o'-a_o'b_o}{R_o^2},&
 \delta_n&=\kappa_2+\frac{b_na_n'-a_nb_n'}{R_n^2},\\
 q_o&=Va_o/R_o,& q_n&=-Va_n/R_n,\\
 p_i&=Vb_i/R_i,& \rho_i&=t^{m_i}R_i.
\end{aligned}
\end{equation}

We recall the notation of \cite{HayashiRuled}. If \(\operatorname{ord}_0\delta=k<\infty\), then \(D\) is called \(k\)-th pseudo-cylindrical. For \(\delta\ne0\), the striction curve \(s\) and the function \(\sigma\) are given by
\begin{equation}\label{eq:sigma}
 s=\gamma-\frac q\delta\xi,\qquad
 \sigma=\delta\left(p-\left(\frac q\delta\right)'\right),\qquad
 s'=\frac{\sigma}{\delta}\xi.
\end{equation}
For finite \(k\), \(s\) extends smoothly to the origin if and only if \(\operatorname{ord}_0q\ge k\). In this case we use the smooth extensions in \eqref{eq:sigma}.

\begin{prop}\label{prop:der}
Put \(x_0=\gamma(0)+u\xi_i(0)\) and \(g=g_{\nu_i,x_0}\). Then
\[
 g^{(m_i+2)}(0)=(m_i+1)!R_i(0)(q_i(0)+u\delta_i(0)).
\]
If \(\delta_i(0)\ne0\), this derivative vanishes if and only if \(x_0=s_i(0)\). At this point,
\[
 g^{(m_i+3)}(0)=-\frac{(m_i+2)!}{2}R_i(0)\sigma_i(0).
\]
\end{prop}
\begin{proof}
Dropping the subscript \(i\), put \(A=g_{\xi,x_0}\), \(C=g_{\xi_d,x_0}\) and \(H=g_{\nu,x_0}\). By \eqref{eq:devframe},
\begin{equation}\label{eq:AC}
 A'=-p+\delta C,\qquad C'=-q-\delta A+\rho H,\qquad H'=-\rho C.
\end{equation}
Since \(A(0)=u\) and \(C(0)=H(0)=0\), we have \(C'(0)=-q(0)-u\delta(0)\). If \(u=-q(0)/\delta(0)\), then \(C''(0)=(-q'+\delta'q/\delta+\delta p)(0)=\sigma(0)\). The assertions follow from \(H'=-t^{m_i}R_i C\).
\end{proof}
For \(G_b\) the signs of both derivatives in Proposition~\ref{prop:der} are reversed. When \(m_i=0\) and \(V=1\), the vanishing conditions for \(\delta_i(0)\ne0\) agree with the corresponding conditions in \cite[Proposition~A.1]{IST2017}.

\subsection{Orders of support functions}
If \(q(0)=\delta(0)=0\), the derivative of order \(m_i+2\) vanishes at every point of the ruling. We now consider the order of the support function at each point of the ruling.

\begin{thm}\label{thm:orders}
Suppose that \eqref{eq:devframe} holds and \(j=\operatorname{ord}_0\rho<\infty\). Put \(P(t)=\int_0^t p(v)\,dv\), \(\Pi=\gamma(0)+\nu(0)^\perp\) and \(L=\gamma(0)+\mathbb R\xi(0)\). Then
\[
 \operatorname{ord}_0g_{\nu,x_0}=
 \begin{cases}
 0 & (x_0\notin\Pi),\\
 j+1 & (x_0\in\Pi\setminus L),\\
 j+2+\operatorname{ord}_0\{q+\delta(u-P)\}
  & (x_0=\gamma(0)+u\xi(0)).
 \end{cases}
\]
The order of a flat function is \(\infty\).
\end{thm}
\begin{proof}
We use \eqref{eq:AC}. The first two assertions follow from \(H(0)\) and \(C(0)\). If \(x_0\in L\), then \(H(0)=C(0)=0\) and
\[
 C'=-\{q+\delta(u-P)\}-\delta\int_0^t\delta(v)C(v)\,dv+\rho H.
\]
If \(\operatorname{ord}_0 C=d<\infty\), then \(d\ge1\) and \(\operatorname{ord}_0 H=j+d+1\). The last two terms have orders greater than \(d-1\). Hence \(\operatorname{ord}_0\{q+\delta(u-P)\}=d-1\). If \(C\) is flat, then both \(H\) and \(q+\delta(u-P)\) are flat. This proves the assertion.
\end{proof}

\begin{cor}\label{cor:striction}
Under the assumptions of Theorem~\ref{thm:orders}, let \(k=\operatorname{ord}_0\delta<\infty\).
The striction curve extends smoothly to the origin if and only if there is a point of \(L\) at which the order of the support function is strictly greater than at every other point of \(L\). More precisely, if \(\operatorname{ord}_0q\ge k\), then for \(x_0\in L\),
\[
 \operatorname{ord}_0g_{\nu,x_0}=
 \begin{cases}
 j+k+2 & (x_0\ne s(0)),\\
 j+\operatorname{ord}_0\sigma+3 & (x_0=s(0)).
 \end{cases}
\]
If \(\operatorname{ord}_0q<k\), the order is \(j+\operatorname{ord}_0q+2\) on \(L\).
\end{cor}
\begin{proof}
If \(\operatorname{ord}_0q<k\), then \(q+\delta(u-P)\) has the same order as \(q\) for any \(u\). Otherwise write \(q+\delta(u-P)=\delta(q/\delta+u-P)\). The second factor vanishes at the origin if and only if \(x_0=s(0)\). In this case it equals
\(-\int_0^t(\sigma/\delta)(v)\,dv\), so that the product has order \(\operatorname{ord}_0\sigma+1\). Since \(\operatorname{ord}_0\sigma\ge k\), the assertion follows.
\end{proof}

\section{Contact of lines of curvature with contours, plane sections and self-intersection curves}\label{sec:principal-developables}
\subsection{Support functions along a line of curvature}
Let \(\gamma(0)=0\). Along a line of curvature, \(\kappa_3\equiv0\), and hence
\begin{equation}\label{eq:principalframe}
 e'=\kappa_1 b+\kappa_2 n,\qquad b'=-\kappa_1e,\qquad n'=-\kappa_2e.
\end{equation}
Thus \(\delta_o=\kappa_1\) if \(\kappa_2\) has finite order, and \(\delta_n=\kappa_2\) if \(\kappa_1\) has finite order. We first compare the support function with respect to \(b\) with the height function in the fixed direction \(b(0)\).

\begin{prop}\label{prop:origin}
Suppose that
\[
 \kappa_1=A_1t^k+O(t^{k+1}),\quad
 \kappa_2=A_2t^r+O(t^{r+1}),\quad
 V=V_0t^l+O(t^{l+1}),\qquad A_1A_2V_0\ne0.
\]
Then
\[
\begin{aligned}
 g_{b,0}(t)&=\frac{A_1V_0}{(l+1)(k+l+2)}t^{k+l+2}+O(t^{k+l+3}),\\
 g_{n,0}(t)&=\frac{A_2V_0}{(l+1)(r+l+2)}t^{r+l+2}+O(t^{r+l+3}).
\end{aligned}
\]
\end{prop}
\begin{proof}
Since \(\gamma'=Ve\), we have \(\langle\gamma,e\rangle=V_0t^{l+1}/(l+1)+O(t^{l+2})\). The assertion follows from \(g_{b,0}'=\kappa_1\langle\gamma,e\rangle\) and \(g_{n,0}'=\kappa_2\langle\gamma,e\rangle\).
\end{proof}

\begin{prop}\label{prop:height}
Under the assumptions of Proposition~\ref{prop:origin}, put \(a=b(0)\). Then
\begin{align*}
 g_{n,a}-g_{n,0}=\langle n,a\rangle
 &=-\frac{A_1A_2}{(k+1)(k+r+2)}t^{k+r+2}+O(t^{k+r+3}),\\
 \langle\gamma,a\rangle
 &=\frac{A_1V_0}{(k+1)(k+l+2)}t^{k+l+2}+O(t^{k+l+3}).
\end{align*}
In particular, \(\operatorname{ord}_0g_{b,0}=\operatorname{ord}_0\langle\gamma,a\rangle\) and
\[
 \lim_{t\to0}\frac{g_{b,0}(t)}{\langle\gamma(t),a\rangle}=\frac{k+1}{l+1}.
\]
\end{prop}
\begin{proof}
By \eqref{eq:principalframe},
\[
 \langle e(t),a\rangle=\langle e(t),b(0)-b(t)\rangle
 =\frac{A_1}{k+1}t^{k+1}+O(t^{k+2}).
\]
Integrating \(\langle n,a\rangle'=-\kappa_2\langle e,a\rangle\) and
\(\langle\gamma,a\rangle'=V\langle e,a\rangle\), we obtain the formulas. The last assertion follows from Proposition~\ref{prop:origin}.
\end{proof}

\subsection{Contact with a contour and a plane section}\label{sec:osc-dev}
Let \(F=W,X\) or \(Y\), and let \(a=b(0)\) along the line of curvature. We write
\[
 c_i(t)=(u_i(t),t^m),\qquad i=P,C,S,
\]
for the source curves of the line of curvature, the contour in the direction \(a\) and the section by \(a^\perp\), respectively. We take the lines of curvature of Section~\ref{sec:lines} and choose the contour and the plane section as follows. With the source coordinates and the parameter fixed, we put
\[
 L_C=\operatorname{ord}_0(u_P-u_C),\qquad
 L_S=\operatorname{ord}_0(u_P-u_S).
\]
Thus, if \(L_C\) is finite, \(c_P\) and \(c_C\) have the same \((L_C-1)\)-jet and different \(L_C\)-jets. We use the same convention for \(L_S\).

We retain the assumptions of Sections~\ref{sec:X}--\ref{sec:lines}. For \(W\), take either root in Proposition~\ref{wu:10}. For \(X\) with \(a_{03}=0\), let \(h=h_{2m}\) be a simple root of \eqref{eq:ch4-8} and assume that
\[
 a_{20}-2ha_{12}\ne0,\qquad Q=4a_{20}h^2+4a_{12}h+a_{04}/3\ne0.
\]
For \(X\) with \(a_{03}\ne0\), assume \(a_{20}\ne0\) and take \(h_{2m}=0\). For \(Y\), assume \(a_{0,s}\ne0\) and take either root of \eqref{eq:ch5-6}. In each case, we replace the parameter \(v\) by \(t^m\).

Put \(\Phi=\langle F_u\times F_v,a\rangle\) and \(\Psi=\langle F,a\rangle\). Since \(\Psi_u(0,0)\ne0\), the equation \(\Psi=0\) determines \(u\) uniquely as a smooth function of \(v\) near the origin. For \(W\) and \(Y\), the contour is given by \(\Phi=0\) since \(\Phi_u(0,0)\ne0\). For \(X\), we take the solution \(u=u(v)\) of \(\Phi=0\) satisfying \(u(v)=O(v^2)\). Indeed, substituting \(u=v^2 z\) in \(\Phi\) and dividing by \(v^3\), we obtain at \(v=0\) a function of the form \(\alpha z+\beta\), where \(\alpha\) is a nonzero multiple of \(a_{20}-2ha_{12}\) (\(h=0\) if \(a_{03}\ne0\)). Thus \(u(v)\) is uniquely determined.

\begin{thm}\label{thm:exact-contact}
With the above notation, suppose that \(k=\operatorname{ord}_0\kappa_1<\infty\). Then \(L_S=\operatorname{ord}_0g_{b,0}\) and
\[
\begin{array}{c|cc}
 F & L_C & L_S\\ \hline
 W & k+2m+1 & k+2m+1\\
 X\ (a_{03}=0) & k+2m+1 & k+2m+1\\
 X\ (a_{03}\ne0) & k+m+1 & k+2m+1\\
 Y & k+sm+1 & k+sm+1
\end{array}
\]
In particular, \(L_C=L_S\) except for \(X\) with \(a_{03}\ne0\), in which case \(L_S-L_C=m\).
\end{thm}

\begin{proof}
Write \((F_u\times F_v)\circ c_P=t^\ell\mathcal N(t)\), where \(\mathcal N(0)\ne0\). Then
\[
 \Phi\circ c_P=t^\ell\|\mathcal N\|(g_{n,a}-g_{n,0}),\qquad
 \Psi\circ c_P=\langle\gamma,a\rangle.
\]
By Proposition~\ref{prop:height}, we have
\[
 \operatorname{ord}_0(\Phi\circ c_P)=\ell+k+r+2,\qquad
 \operatorname{ord}_0(\Psi\circ c_P)=k+\operatorname{ord}_0 V+2,
\]
where \(r=\operatorname{ord}_0\kappa_2\). As \(\Psi\circ c_S=0\) and \(\Psi_u(0,0)\ne0\), the latter order equals \(L_S\).
Similarly, \(\Phi\circ c_C=0\) gives
\[
 \Phi\circ c_P=(u_P-u_C)H,\qquad
 H(t)=\int_0^1\Phi_u\bigl(u_C(t)+x(u_P(t)-u_C(t)),t^m\bigr)\,dx.
\]
Thus \(d=\operatorname{ord}_0 H\) is finite and \(L_C=k+r+\ell+2-d\).

For \(W\) and \(Y\), \(\Phi_u(0,0)\ne0\). For \(X\), up to a nonzero constant factor, we have
\[
 \Phi_u(u,t^m)=(a_{20}-2h_{2m}a_{12})t^m+O(t^{2m})
 \qquad (u=O(t^{2m})).
\]
The coefficient is nonzero by assumption (\(h_{2m}=0\) if \(a_{03}\ne0\)). This expansion holds uniformly on the segment joining \(u_C(t)\) and \(u_P(t)\). Thus \(d=m\) for \(X\). Together with the leading terms of the velocity, the cross product and \(\kappa_2\) in Sections~\ref{sec:X}--\ref{sec:lines} and \cite{Hayashi}, we obtain
\[
\begin{array}{c|cccc}
 F&r&\ell&d&\operatorname{ord}_0 V\\ \hline
 W&m-1&m&0&2m-1\\
 X\ (a_{03}=0)&2m-1&m&m&2m-1\\
 X\ (a_{03}\ne0)&m-1&m&m&2m-1\\
 Y&m-1&(s-1)m&0&sm-1
\end{array}
\]
Substitution gives the assertion.
\end{proof}

Since \(\delta_o=\kappa_1\), the integer \(k\) in Theorem~\ref{thm:exact-contact} is the order of the pseudo-cylindrical osculating developable. Thus we can recover this order from \(L_C\) or \(L_S\).
\begin{cor}\label{cor:ch6-order-contact}
Under the assumptions of Theorem~\ref{thm:exact-contact}, we have
\[
k\in\{m-1,2m-1,3m-1,\ldots\}.
\]
Moreover, \(k\ge2m-1\) if and only if the preimages of the line of curvature and the contour in the direction of \(b(0)\) have the same jets of the order indicated below.
\begin{enumerate}
\item For a Whitney umbrella, the \((4m-1)\)-jets agree.
\item For a singular point of \((u,v^2,0)\) type with \(a_{03}=0\), the \((4m-1)\)-jets agree.
\item For a singular point of \((u,v^2,0)\) type with \(a_{03}\ne0\), the \((3m-1)\)-jets agree.
\item For a singular point of \((u,uv,0)\) type, the \(((s+2)m-1)\)-jets agree.
\end{enumerate}
\end{cor}

\begin{proof}
Let \(\widehat\delta_o\) denote the function for the parameter \(v\). The chain rule applied to the Darboux frame gives
\[
\delta_o(t)=mt^{m-1}\widehat\delta_o(t^m).
\]
Thus \(k=m-1+m\operatorname{ord}_0\widehat\delta_o\). The jet conditions follow from Theorem~\ref{thm:exact-contact}.
\end{proof}

\begin{cor}\label{cor:ch6-cylinder-coincidence}
For the curves chosen above, without assuming finite order of vanishing of \(\kappa_1\), the following conditions are equivalent.
\begin{enumerate}
\item The osculating developable is a cylinder.
\item \(\delta_o\equiv0\).
\item The line of curvature is also a geodesic on the regular part.
\item The line of curvature lies on the contour in the direction of \(b(0)\).
\item The line of curvature lies in the fixed plane \(b(0)^\perp\).
\item \(g_{b,0}\equiv0\).
\end{enumerate}
\end{cor}

\begin{proof}
Along a line of curvature, we have
\[
\delta_o=\kappa_1,\qquad
b'=-\kappa_1e,\qquad
n'=-\kappa_2e,
\]
and \(\kappa_2\ne0\) away from \(t=0\). Each of the first three conditions is equivalent to \(b\equiv b(0)\). The equivalence with the fourth and fifth conditions follows from Proposition~\ref{wu:common-principal}.
Finally, \(g_{b,0}'=\kappa_1\langle\gamma,e\rangle\) and \(\langle\gamma,e\rangle\) does not vanish for sufficiently small \(t\ne0\). Thus the second and sixth conditions are equivalent.
\end{proof}

\subsection{Coefficients of the differences}
We write \([t^j]f\) for the coefficient of \(t^j\) in \(f\).
\begin{thm}\label{thm:coeff}
Under the assumptions of Theorem~\ref{thm:exact-contact}, put \(H_d=[t^d]H\), where \(H\) and \(d\) are as in its proof. Then
\[
\begin{aligned}
 {}[t^{L_C}](u_P-u_C)&=-\frac{\|\mathcal N(0)\| A_1 A_2}{H_d(k+1)(k+r+2)},\\
 {}[t^{L_S}](u_P-u_S)&=\frac{V_0 A_1}{\Psi_u(0,0)(k+1)(k+l+2)}.
\end{aligned}
\]
Here \(A_1,A_2,V_0\) are as in Proposition~\ref{prop:origin}.
\end{thm}
\begin{proof}
The first equality follows by comparing the first nonzero coefficients of
\(t^\ell\|\mathcal N\|(g_{n,a}-g_{n,0})=(u_P-u_C)H\) using Proposition~\ref{prop:height}. For the second equality, write
\(\Psi\circ c_P=(u_P-u_S)J\) by the same division, where \(J(0)=\Psi_u(0,0)\), and use the expansion of \(\langle\gamma,a\rangle\).
\end{proof}
In particular, \(A_1=[t^k]\delta_o\) and \(A_2=[t^r]\delta_n\). Thus both invariants occur in the first formula, even when the coefficient of \(t^{m-1}\) in \(\kappa_1\) vanishes.

\begin{figure}[!htbp]
\centering
\includegraphics[width=\linewidth]{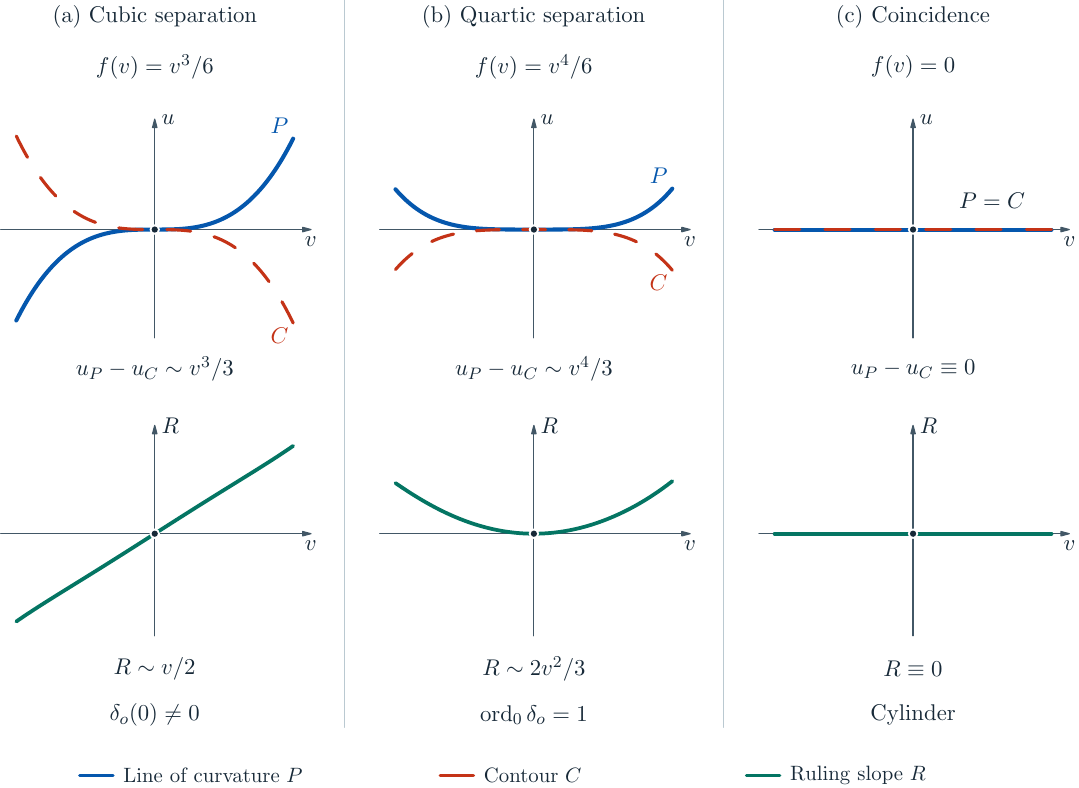}
\caption{\small Contact in the source (top) and the slope of the ruling projected onto the \((-x,y)\)-plane (bottom). Each row uses a common scale across the three columns, with \(|v|\le0.44\). In (a) and (b), numerical integration gives the blue curve and the corresponding ruling slope. In (c) the two source curves coincide.}
\label{fig:contact}
\end{figure}

\begin{ex}\label{ex:contact}
In Figure~\ref{fig:contact}, we illustrate Theorem~\ref{thm:exact-contact} and Corollary~\ref{cor:ch6-cylinder-coincidence} with \(m=1\). Set
\[
 X_f(u,v)=\left(u,\frac{v^2}{2},\frac{u^2}{2}+\frac{v^4}{4}+uf(v)+u^3v\right),
 \qquad f(v)=\frac{v^3}{6},\ \frac{v^4}{6},\ 0.
\]
In all three cases \(q_v(u,0)=u^3\), and \(h_2=0\) is a simple root of~\eqref{eq:ch4-8}.
Write \(u_P(v)\) and \(u_C(v)\) for the line of curvature with \(h_2=0\) and the contour in the \(x\)-direction in the source. The first model is that of Figure~\ref{fig:jets}. To measure the change of the osculating rulings, set
\[
 R(v)=-b_y(v)/b_x(v).
\]
Here \(b(0)=(-1,0,0)\) and \(e(0)=(0,1,0)\). Since \(b'=-\delta_o e\), we have \(R'=-(1+O(v))\delta_o\).

For \(f(v)=v^d/6\), \(d=3,4\), the contour equation is \(u+f(v)+3u^2v=0\). We obtain
\[
 u_C=-f(v)+O(v^{d+1}),\qquad
 u_P=f(v)+O(v^{d+1}),\qquad R=\frac d6 v^{d-2}+O(v^{d-1}).
\]
Indeed, for \(v>0\) and \(v<0\) separately, we write the surface as a graph \(z=g(x,y)\), where \(x=u\) and \(y=v^2/2\).
Since \(h_2=0\), we have \(u_P=O(v^3)\). Along the line of curvature \(u=u_P(v)\),
\(g_{xx}=1+O(v),\ g_{yy}=2+O(v)\) and
\(g_{xy}=f'(v)/v+O(v^{d-1})\).
The matrix of the first fundamental form is \(I_2+O(v^4)\). Thus the principal direction \((p,1)\) tending to \((0,1)\) satisfies \(p=f'(v)/v+O(v^{d-1})\).
Now \(u_P'=vp\) and \(R=p+O(v^4)\), giving the expansions.

Thus \(L_C=d\). If \(\kappa_1\) were flat, then \(b-b(0)\) and hence \(\langle n,b(0)\rangle\) would be flat, contrary to \(L_C=d\) and the factorization of \(\Phi\circ c_P\) above. Thus \(k\) is finite, and Theorem~\ref{thm:exact-contact} gives \(k=d-3\), in agreement with the expansion of \(R\). For \(f=0\), \(u=0\) gives both curves since the mixed coefficients of the two fundamental forms vanish there for \(v\ne0\). The ruling direction is constant. Thus the three cases give, respectively, \(\delta_o(0)\ne0\), a simple zero of \(\delta_o\), and a cylinder.
\end{ex}

\newpage

\begin{figure}[!htbp]
\centering
\includegraphics[width=.92\linewidth]{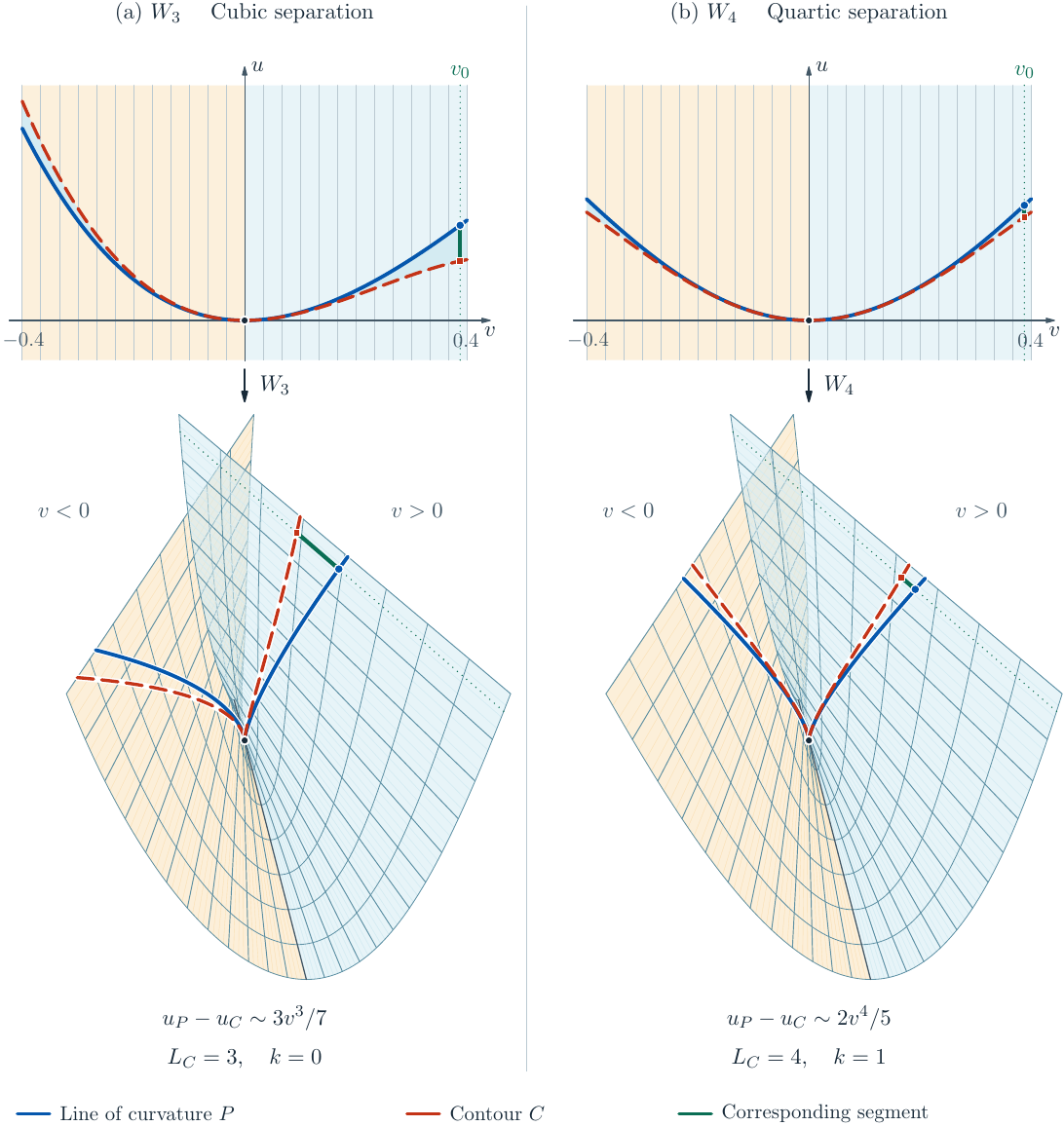}
\caption{\small The line of curvature \(P\) and the contour \(C\) in the source (top) and on \(W_j\) (bottom). The green segments correspond to \(v_0=31/80\). The blue dot and the red square mark the points on \(P\) and \(C\), respectively. The colors distinguish the signs of \(v\) in both rows. We compute \(P\) numerically.}
\label{fig:whitney-contact}
\end{figure}

\begin{ex}\label{ex:whitney-contact}
We compare two Whitney umbrellas for which the lines of curvature have the same limiting tangent directions. Let
\[
 W_j(u,v)=\left(u,uv+\frac{v^{j+1}}{j+1},\frac{v^2}{2}\right),
 \qquad j=3,4.
\]
Take \(m=1\) and the line of curvature \(P\) with \(h_2=1/\sqrt{2}\).
Since \(b(0)\) is parallel to \((-1,0,\sqrt{2})\), the corresponding contour \(C\) is given by
\[
 u_C(v)=\frac{v^2}{\sqrt{2}}-v^j.
\]
We have
\[
 u_P(v)=\frac{v^2}{\sqrt{2}}-\frac{2(j-1)}{3j-2}v^j+O(v^{j+1}).
\]
Indeed, we write \(y=xv+v^{j+1}/(j+1)\) with \(v=\pm\sqrt{2z}\) for \(z>0\). Put
\[
 p=u_P'/v,\qquad w=(u_P+v^j)/v,\qquad D=(j-1)v^{j-2}-u_P/v^2.
\]
The principal direction \((p,1)\) in the \(xz\)-plane satisfies
\[
 (1+v^2)(p^2+Dp)+Dvw-1-w^2=0.
\]
For \(j=4\), the coefficient of \(v^3\) in \(u_P\) vanishes by comparing the coefficients of \(v\) in this equation. Substituting \(u_P=v^2/\sqrt{2}+Av^j+O(v^{j+1})\) and comparing the coefficients of \(v^{j-2}\), we obtain \((3j-2)A+2(j-1)=0\).
Thus
\[
 u_P(v)-u_C(v)=\frac{j}{3j-2}v^j+O(v^{j+1}).
\]
The curve \(P\) crosses \(C\) in the source for \(j=3\) and stays on one side of \(C\) for \(j=4\). Since the contact with the section \(u_S=v^2/\sqrt{2}\) is finite, \(\delta_o=\kappa_1\) cannot be flat. Otherwise \(b-b(0)\) and hence \(\langle\gamma,b(0)\rangle\) would be flat. Theorem~\ref{thm:exact-contact} now gives \(k=j-3\).

Figure~\ref{fig:whitney-contact} shows how these curves correspond under \(W_j\). Put \(\gamma_i(v)=W_j(u_i(v),v)\) for \(i=P,C\). For each fixed \(v\), the segment joining the two source points maps to a segment of a ruling. Indeed,
\[
 \gamma_P(v)-\gamma_C(v)=(u_P(v)-u_C(v))(1,v,0).
\]
Thus \(\|\gamma_P(v)-\gamma_C(v)\|=\sqrt{1+v^2}\,|u_P(v)-u_C(v)|\), and the order of the difference is preserved for this common parameter.
\end{ex}

\subsection{The line of curvature and the self-intersection curve}\label{sec:normal-dev}
We now consider \(G_b\). Suppose that \(\kappa_1=t^k a(t)\), \(a(0)\ne0\), and put \(\varepsilon=\operatorname{sgn}(a(0))\). By \eqref{eq:inv} we have
\[
 \xi_n=\varepsilon n,\quad \nu_n=-b,\quad \rho_n=t^k|a|,\quad
 p_n=0,\quad q_n=-\varepsilon V,\quad \delta_n=\kappa_2.
\]
If \(V/\kappa_2\) extends smoothly to the origin, then
\begin{equation}\label{eq:normalstriction}
 s_n=\gamma+\frac{V}{\kappa_2}n,\qquad
 \sigma_n=\varepsilon\kappa_2\left(\frac V{\kappa_2}\right)'.
\end{equation}
For \(W\) and \(Y\) with \(s\) even we take the self-intersection curves of \cite{Hayashi} and Theorem~\ref{ch5:3}, respectively. For \(X\) with \(a_{03}\ne0\) there is no curve \(u=u(v)=O(v^2)\) giving double points for \(v\ne0\), since the divided difference of the third component at \(v\) and \(w=\omega(u,v)\) has leading term \(a_{03}v^2/6\).

For \(X\), suppose that \(a_{03}=0\). Let \(h\) be a root of the equation for the directions of lines of curvature and \(r_D\) a root of the equation for the directions of the self-intersection curve. Thus
\[
a_{12}(4h^2-1)+2h\left(\frac{a_{04}}3-a_{20}\right)=0,
\quad
60a_{21}r_D^2+20a_{13}r_D+a_{05}=0.
\]
Assume that both roots are simple and that
\[
Q=4a_{20}h^2+4a_{12}h+\frac{a_{04}}3\ne0.
\]

Subtracting the \(u\)-component of the preimage of the self-intersection curve from that of the line of curvature gives \((h-r_D)t^{2m}+O(t^{3m})\). Moreover,
\[
\delta_n(t)
=
\frac{mQ}{\sqrt{1+4h^2}}t^{2m-1}
+O(t^{3m-1}).
\]
By substituting the expansion of the line of curvature in the formula of Section~\ref{sec:X}, the signed normal curvature \(K=\kappa_2/V\) extends to \(t=0\), with expansion
\[
K(t)
=
\frac{Q}{1+4h^2}
+
\frac{60a_{21}h^2+20a_{13}h+a_{05}}
{8(1+4h^2)}
t^m+O(t^{2m}).
\]
Consequently,
\[
\begin{aligned}
\frac{V}{\kappa_2}
={}&
\frac{1+4h^2}{Q}\\
&-\frac{
(1+4h^2)(60a_{21}h^2+20a_{13}h+a_{05})
}{
8Q^2
}
t^m+O(t^{2m}),
\end{aligned}
\]
\[
\begin{aligned}
\sigma_n(t)
={}&
-\frac{\varepsilon m^2\sqrt{1+4h^2}}{8Q}
\left(60a_{21}h^2+20a_{13}h+a_{05}\right)t^{3m-2}\\
&+O(t^{4m-2}).
\end{aligned}
\]

Let \(c_P(t)=(u_P(t),t^m)\) and \(c_D(t)=(u_D(t),t^m)\) be curves such that \(F\circ c_P\) and \(F\circ c_D\) are the line of curvature and the self-intersection curve considered above, respectively. Denote the coefficient of \(t^i\) in \(g(t)\) by \([t^i]g\), and put
\[
 D_i=[t^i](u_P-u_D).
\]

\begin{thm}\label{thm:normal-double}
Under the assumptions for each case, the following hold for the normal developable along \(F\circ c_P\).
\begin{enumerate}
\item For a Whitney umbrella \(W\),
\[
 [t^{m-1}]\delta_n
 =-\frac{3m\operatorname{sgn}(a_{02})}{\sqrt{4h_{2m}^2+a_{02}^2}}\,D_{2m}.
\]
\item For \(Y\) with \(a_{0,s}\ne0\) and \(s\) even, put \(Z=s!h_{sm}\) and \(D=a_{0,s}^2+b_s^2\). Then
\[
 [t^{m-1}]\delta_n
 =-\frac{m(s+1)a_{0,s}(s-1)!}{\sqrt{Z^2+D}\sqrt D}\,D_{sm}.
\]
In both cases the coefficient is nonzero. In particular, the two image curves have distinct limiting tangent lines.
\item For \(X\) with \(a_{03}=0\), let \(h,r_D\) be the simple roots chosen above and suppose that \(Q\ne0\). Put \(B_{h,r_D}=60a_{21}(h+r_D)+20a_{13}\). Then \(D_{2m}=h-r_D\) and
\[
 [t^m]K=\frac{B_{h,r_D}}{8(1+4h^2)}\,D_{2m},\qquad
 [t^{3m-2}]\sigma_n
 =-\frac{\varepsilon m^2\sqrt{1+4h^2}}{8Q}\,B_{h,r_D}D_{2m}.
\]
If \(B_{h,r_D}\ne0\), the two image curves have the same limiting tangent line if and only if \([t^m]K=0\), or equivalently, \(\operatorname{ord}_0\sigma_n\ge4m-2\).
\end{enumerate}
\end{thm}

\begin{proof}
For \(W\), put \(h=h_{2m}\). By \cite{Hayashi}, \(u_D=-(b_3/6)t^{2m}+O(t^{3m})\). The expansion of \(\kappa_2\) gives
\[
 [t^{m-1}]\delta_n=-\frac{3m\operatorname{sgn}(a_{02})}{\sqrt{4h^2+a_{02}^2}}
 \left(h+\frac{b_3}{6}\right).
\]
Since \(2h^2+b_3h-a_{02}^2=0\), we have \(6h(h+b_3/6)=4h^2+a_{02}^2\ne0\).
For \(Y\), Theorem~\ref{ch5:3} gives
\[
 D_{sm}=h_{sm}-\frac{b_sa_{0,s+1}-a_{0,s}b_{s+1}}{a_{0,s}(s+1)!}.
\]
Substitution into~\eqref{eq:ch5-2} gives the second formula since \(\delta_n=\kappa_2\). The expression is nonzero since the equation for \(Z\) gives \(Z(Z-(b_sa_{0,s+1}-a_{0,s}b_{s+1})/a_{0,s})=sD\), so \(Z\) cannot equal \((b_sa_{0,s+1}-a_{0,s}b_{s+1})/((s+1)a_{0,s})\).
For \(X\), the equation for \(r_D\) gives
\[
 60a_{21}h^2+20a_{13}h+a_{05}=(h-r_D)B_{h,r_D}.
\]
The formulas follow from the expansions of \(K\) and \(\sigma_n\). The limiting tangent lines are spanned by \((2h,1,0)\) and \((2r_D,1,0)\), respectively, which proves the last assertion.
\end{proof}

\begin{thm}\label{thm:common-tangent}
In the third case of Theorem~\ref{thm:normal-double}, suppose that \(B_{h,r_D}\ne0\). Then the following conditions are equivalent.
\begin{enumerate}
\item The line of curvature \(F\circ c_P\) and the self-intersection curve \(F\circ c_D\) corresponding to \(r_D\) have the same limiting tangent line.
\item \(D_{2m}=0\).
\item \([t^m]K=0\).
\item \(\operatorname{ord}_0\sigma_n\ge4m-2\).
\item \(\operatorname{ord}_0g_{b,s_n(0)}\ge k+4m+1\).
\end{enumerate}
\end{thm}
\begin{proof}
The first four conditions are equivalent by Theorem~\ref{thm:normal-double}. Since \(Q\ne0\), \(V/\kappa_2=1/K\) extends smoothly to the origin. Applying Corollary~\ref{cor:striction} to \(\nu_n=-b\) and using \(\operatorname{ord}_0\rho_n=k\), we obtain
\[
 \operatorname{ord}_0g_{b,s_n(0)}=k+\operatorname{ord}_0\sigma_n+3.
\]
This proves the equivalence of the last two conditions.
\end{proof}
If \(h\ne r_D\) and \(B_{h,r_D}=0\), then \(h\) is another root of the equation for the self-intersection directions. Thus the vanishing of \([t^m]K\) alone does not imply that \(h=r_D\).

\end{document}